\documentclass[11pt,reqno]{amsart}
\usepackage[T1]{fontenc}
\usepackage[utf8]{inputenc}
\usepackage{lmodern}
\ifdefined\pdfgentounicode
  \input{glyphtounicode}
\fi
\usepackage[a4paper,hmargin=30mm,vmargin=27mm]{geometry}
\usepackage{amsmath,amssymb,amsthm,mathtools,mathrsfs}
\usepackage{enumitem,microtype,xcolor}
\usepackage[colorlinks=true,linkcolor=blue!50!black,citecolor=blue!50!black,urlcolor=blue!50!black]{hyperref}
\newtheorem{theorem}{Theorem}[section]
\newtheorem{proposition}[theorem]{Proposition}
\newtheorem{lemma}[theorem]{Lemma}

\theoremstyle{definition}

\theoremstyle{remark}

\numberwithin{equation}{section}
\AtBeginDocument{%
  \begingroup
    \normalfont\normalsize
    \global\normalparindent=4\fontdimen2
  \endgroup
  \parindent=\normalparindent
  \listparindent=\normalparindent
}
\setlist{listparindent=\normalparindent}
\setlist[enumerate]{label=\textup{(\roman*)},leftmargin=2.1em}
\setlist[itemize]{leftmargin=1.8em}
\newcommand{\doi}[1]{\href{https://doi.org/#1}{doi:\nolinkurl{#1}}.}
\newcommand{\arx}[1]{\href{https://arxiv.org/abs/#1}{arXiv:\nolinkurl{#1}}}

\newcommand{\R}{\mathbb R}
\newcommand{\N}{\mathcal N}
\newcommand{\Rm}{\mathrm{Rm}}
\newcommand{\cR}{\mathcal R}
\newcommand{\vol}{\mathrm{vol}}
\newcommand{\Ric}{\mathrm{Ric}}
\newcommand{\rk}{\operatorname{rank}}
\newcommand{\tr}{\operatorname{tr}}
\newcommand{\dist}{\operatorname{dist}}
\newcommand{\dd}{\mathrm d}
\newcommand{\pair}[2]{\langle #1,#2\rangle}
\newcommand{\norm}[1]{\lVert #1\rVert}
\newcommand{\hull}{\overline{\operatorname{conv}}\,}
\newcommand{\inter}{\operatorname{int}}
\newcommand{\VV}{\mathcal V}
\makeatletter
\@ifundefined{subjclassname@2020}
  {\@namedef{subjclassname@2020}{\textup{2020} Mathematics Subject Classification}}{}
\makeatother

\newcommand{\Scal}{\mathrm{Scal}}
\newcommand{\Z}{\mathbb Z}

\newcommand{\relint}{\operatorname{relint}}
\newcommand{\cof}{\operatorname{cof}}
\newcommand{\diver}{\operatorname{div}}

\hypersetup{pdftitle={Vanishing of simplicial volume for closed nonpositively curved four-manifolds with zero Euler characteristic},
  pdfauthor={Inkang Kim, Xiaojun Lai, Xueyuan Wan}}
\title[Vanishing of simplicial volume in dimension four]
{Vanishing of simplicial volume for closed
nonpositively curved four-manifolds
with zero Euler characteristic}
\author{Inkang Kim}
\address{Inkang Kim: School of Mathematics, Korea Institute for Advanced Study (KIAS),
85 Hoegiro, Dongdaemun-gu, Seoul 02455, Republic of Korea}
\email{inkang@kias.re.kr}

\author{Xiaojun Lai}
\address{Xiaojun Lai: School of Mathematical Sciences, Chongqing University of Technology, Chongqing 400054, China}
\email{xiaojun\_lai@stu.cqut.edu.cn}

\author{Xueyuan Wan}
\address{Xueyuan Wan: Mathematical Sciences Research Center, Chongqing University of Technology,
Chongqing 400054, China}
\email{xwan@cqut.edu.cn}
\date{December 15, 2026}

\begin{document}
\begin{abstract}
In this paper, we prove that the simplicial volume of a closed
nonpositively curved four-manifold vanishes if its Euler
characteristic is zero. Together with a result of the first and
third authors, this proves a conjecture of Connell, Ruan and Wang.
The main step is to cut the manifold along finitely many totally
geodesic flat hypersurfaces so that the universal cover of each
piece has a Euclidean factor.
\end{abstract}
\maketitle

\section{Introduction}\label{sec:introduction}

Let $M$ be a closed connected oriented manifold of dimension $n$.
Recall that the simplicial volume of $M$ was defined by Gromov \cite[\S0.2]{Gr82} as
\[
 \norm M=\inf\left\{\sum_{i=1}^m |a_i|\,\middle|\,
     \sum_{i=1}^m a_i\sigma_i\ \text{is a real singular cycle representing }[M]\right\},
\]
where $a_i\in\R$, $\sigma_i$ are singular $n$-simplices and $[M]\in H_n(M;\R)$ is the fundamental class.
We write $\chi(M)=\sum_{j=0}^n(-1)^j\dim H_j(M;\R)$ for the Euler characteristic. For a closed oriented surface
$S$ of genus $g\ge1$, one has $\norm S=4g-4=-2\chi(S)$ (see \cite[\S0.2]{Gr82}). The product of two closed
hyperbolic surfaces gives a similar example in dimension four.
In fact, if the universal cover of $M$ is isometric to $\mathbb H^2\times\mathbb H^2$,
Bucher-Karlsson \cite[Theorem~1 and its consequence for $\chi$]{Bu08} proved that
\[
                    \norm M=6\chi(M).
\]
Here $\mathbb H^k$ denotes the real hyperbolic space of dimension $k$ and
sectional curvature $-1$.

In connection with these two invariants, Gromov \cite[p.~232]{Gr93} raised the
following question. If a closed aspherical manifold has zero
simplicial volume, does its Euler characteristic vanish?
Recall that a manifold is said to be \emph{aspherical} if its
universal cover is contractible. For related questions we refer
to L\"oh, Moraschini and Raptis \cite[Question~1.1 and \S2]{LMR} and L\"oh and Raptis \cite{LR}.
A partial answer is given by a theorem of Bucher in the paper of
Bucher, Francaviglia and Rago \cite[Theorem~1.5]{BFR}. Namely, for a closed oriented
smooth manifold admitting an immersed straightening, one has
$|\chi(M)|\le C_n\norm M$, where $C_n$ depends only on the dimension. In particular, one
requires that almost every ordered $(n+1)$-tuple in the universal cover
give an immersed straight $n$-simplex (see \cite[Definitions~2.4 and~2.6]{BFR}).

By the Cartan--Hadamard theorem, a complete Riemannian manifold of
nonpositive sectional curvature is aspherical. For such manifolds
one may also ask the converse question. In dimension six the
converse does not hold. In fact, let $N$ be a closed oriented
hyperbolic three-manifold. Then $\chi(N\times N)=0$, while $\norm{N\times N}\ge\norm N^2>0$ by the product
inequality and the positivity of the simplicial volume of a
hyperbolic manifold (see \cite[Proposition~3.19]{LMR}, \cite[\S0.3]{Gr82}).

\subsection{The main result}
For four-manifolds of nonpositive sectional curvature, Connell,
Ruan and Wang conjectured that the two questions have affirmative
answers (see \cite[Conjecture~4]{CRW}). In this paper, we prove the following theorem.
Throughout the paper all Riemannian metrics are smooth and $K$
denotes the sectional curvature.

\begin{theorem}[Connell--Ruan--Wang conjecture]\label{thm:crw}
Let $(M,g)$ be a closed Riemannian four-manifold with $K\le0$.
Then
\[
                   \norm M=0\quad\Longleftrightarrow\quad\chi(M)=0 .
\]
\end{theorem}

Recall that the minimal volume of $M$ is defined by
\[
 \operatorname{MinVol}(M)=
 \inf\{\vol_h(M): h\text{ is a smooth Riemannian metric on }M,\ |K_h|\le1\}.
\]
Here the metrics $h$ may have sectional curvatures of either sign.
Our main result is the following theorem.

\begin{theorem}\label{thm:main}
Let $(M,g)$ be a closed Riemannian four-manifold with $K\le0$.
If $\chi(M)=0$, then $\operatorname{MinVol}(M)=0$ and hence $\norm M=0$.
\end{theorem}

For the other implication we use a theorem of the first and third
authors. Throughout this paper \cite{KW} refers to the 36-page
revision dated December 14, 2026.

\begin{theorem}[{\cite[Theorem~1.1, p.~2]{KW}}]\label{thm:kw}
Let $M$ be a closed nonpositively curved four-manifold.
If $\chi(M)\ne0$, then $\norm M>0$.
\end{theorem}

Thus Theorem~\ref{thm:crw} follows from Theorems~\ref{thm:main} and~\ref{thm:kw}. The proof of
Theorem~\ref{thm:main} is independent of Theorem~\ref{thm:kw}. In particular, we shall
derive the curvature identities needed for the vanishing theorem
in Section~\ref{sec:localinput}.

For a connected nonorientable manifold we take half the simplicial
volume of its orientation double cover. Since the Euler
characteristic also doubles, it suffices to prove
Theorem~\ref{thm:crw} in the oriented case. For the minimal volume
we shall construct the metrics on $M$ itself. We may assume that
$M$ is connected, since the Euler characteristic of each component
is nonnegative and the volumes of the components add.

\subsection{The equality case of the Gauss--Bonnet formula}
For a closed oriented Riemannian four-manifold, one has by the
Chern--Gauss--Bonnet formula
\[
                  \chi(M)=\int_M e_g\,\dd\vol_g ,
\]
where $e_g$ denotes the Euler density. Milnor observed that
$e_g\ge0$ if $K\le0$ (see \cite[p.~125]{Ch55}). So in this case
$\chi(M)=0$ if and only if $e_g=0$ at each point. Under this
assumption, Connell, Ruan and Wang \cite[Theorem~I]{CRW} proved
that the Ricci tensor is degenerate at some point. Moreover, each
point where the Ricci tensor is nondegenerate has a neighborhood
foliated by totally geodesic flat hypersurfaces. In the real analytic
case, by using a result of Schroeder \cite[Theorem~2]{Sch89}, they
proved that the universal cover has a nontrivial Euclidean de Rham
factor (see \cite[Corollary~1 and \S5]{CRW}). In particular, the
simplicial volume vanishes in the real analytic case.

It is known that a closed manifold of dimension at least two with
negative sectional curvature has positive simplicial volume
(see \cite[\S0.3]{Gr82}, \cite{IY}). For closed locally symmetric
spaces of noncompact type this was proved by Lafont and Schmidt
\cite[Theorem~1.1]{LaSc}. In the case of nonpositive sectional
curvature, Connell and Wang \cite[Theorem~1.7]{CW} proved that in
dimension three it suffices to assume that the Ricci curvature is
negative. They also gave a sufficient condition in terms of the
curvature at one point \cite[Theorem~1.9]{CW}. In dimension four
this amounts to requiring all sectional curvatures at that point
to be negative. Connell, Ruan and Wang \cite[Theorem~1.1]{CRWi}
proved positivity in the presence of an isolated closed
totally geodesic hypersurface. In particular, any geodesic line at
bounded distance from a lift of such a hypersurface lies in the lift.

\subsection{A geometric decomposition}
Naturally one may ask whether in the smooth case the universal
cover still has a nontrivial Euclidean factor. In general this is
false. We have, however, the following result. Here flatness refers
to the induced metric. By a piece we mean the completion of a
component of the complement in its intrinsic distance. In particular,
the cutting hypersurfaces may be one-sided.

\begin{theorem}\label{thm:pieces}
Let $(M,g)$ be as in Theorem~\ref{thm:main}, with $\chi(M)=0$.
There is a finite, possibly empty, family of pairwise disjoint closed
embedded totally geodesic flat hypersurfaces in $M$ such that the
universal cover of every piece obtained by cutting along them is
isometric to $\R\times Y$ for some metric space $Y$.
\end{theorem}

To see that cutting may be necessary, take the product of a pair of
pants and a flat two-torus.
Give the surface a nonpositively curved metric with flat product
collars, and take all the boundary circles and both circle factors
of the torus to have the same length. In gluing two copies of the
product, interchange the boundary circle with one circle factor
at one boundary component and with the other at a second component.
Then no nonzero parallel vector field on a lifted piece extends to
all the adjacent pieces (see Section~\ref{sec:example}).

Leeb and Scott \cite[Theorem~3.7]{LS} obtained a geometric
characteristic splitting for compact nonpositively curved manifolds.
We shall use their finiteness theorem and modify their convex hull
construction. In Theorem~\ref{thm:pieces} it is the vanishing of
the Euler characteristic which gives a Euclidean factor on the
universal cover of \emph{every} piece. Under additional assumptions
on the Seifert pieces and the centers of the fundamental groups of
the other pieces, Su\'arez-Serrato constructed a polarized
$\mathcal F$-structure by means of compatible torus actions on
finite covers (see \cite[Theorem~1]{SS}). Our cutting hypersurfaces
are not isolated in the above sense, since in an adjacent piece
there are geodesic lines parallel to a line in the lifted hypersurface.
In Section~\ref{sec:collapse} we shall shrink the Euclidean factors
and join the metrics across the cuts to prove Theorem~\ref{thm:main}.

\subsection{Outline of the proof}
At a point $p$ let $\N_p$ be the nullity of the curvature tensor,
i.e., the space of vectors $v$ such that $R(v,x)=0$ for all $x\in T_pM$. A point is \emph{flat}
if its curvature tensor vanishes. The difficulty is that $\dim\N_p$ may
vary and the set of flat points may have interior.

For compact nonpositively curved manifolds with degenerate Ricci
tensor, Guler and Zheng studied the open set where the Ricci tensor
has maximal rank (see \cite[Theorem~1 and Corollary~2a]{GZ}). In the case where $\operatorname{codim}\N_p\le2$ everywhere, Florit
and Ziller obtained a splitting on the nonflat set. Assuming that
the corresponding distribution admits a suitable extension, they
also obtained a decomposition into geometric graph manifolds
(see \cite[Theorems~A and~B]{FZ}). The extension is required to be dense and locally finite.
In our case the nullity may be one-dimensional, and no regularity
is assumed on the set of flat points.

We first prove that $\chi(M)=0$ implies that $\Ric$ is singular
everywhere. The pointwise equality $e_g=0$ still allows an open
set on which $\Ric$ is negative definite. To exclude it we integrate
a divergence over the set where the curvature operator has rank
at least two. The main difficulty is to extend the vector field
across points where the rank drops from three to two.
The theorem of Guler and Zheng then gives a locally parallel
nullity line wherever the nullity has dimension one.
Where the dimension jumps to two we need only a narrow strip along a nullity
geodesic. We construct it in Section~\ref{sec:local} by using
the second Bianchi identity at the points of rank one.

Suppose a lifted piece $B$ does not split off a line. We show that
every complete totally geodesic flat hypersurface in $B$ is a
boundary component. For a family of parallel lines take the
closed convex hull $C$ of the nonflat points on these lines and
the flat planes containing one of them. If $C$ has interior, it
is isometric to $\R\times Q$, where $\dim Q=3$. How can one find a second Euclidean
direction? At a differentiability point of the boundary of $Q$
over the interior of $B$ the Einstein tensor $T$ of $Q$ satisfies
\[
                    T(\nu,\nu)=-K_Q(T_q\partial Q)=0 ,
\]
where $\nu$ is a unit normal. Since $T$ is nonnegative and divergence
free, we can exclude strictly convex supports by integration.
For a nonsmooth boundary we use a local development into $\R^3$.
This gives a complete locally convex immersion of the universal
cover of a boundary component. A result of Jonker and Norman
\cite[proof of Proposition~3]{JN} then gives the desired lines.

We group together all planes at bounded distance from a given
boundary component and take parallelism classes elsewhere. A
shortest segment between distinct classes would have two endpoint
planes in the same three-dimensional normal space after parallel
translation. Moving both endpoints in a common direction gives
a flat strip, a contradiction. This proves Theorem~\ref{thm:pieces}.

Finally we shorten all tangential directions at the cuts so that
the metrics from both sides agree. The volume tends to zero while
the sectional curvatures stay bounded. Gromov's estimate for the
minimal volume gives Theorem~\ref{thm:main}.

\section{The curvature tensor at zero Euler density}\label{sec:localinput}

Let $M$ be a closed connected oriented Riemannian manifold with
$\dim M=4$, $K\le0$ and $\chi(M)=0$. Denote by $X=\widetilde M$ its Riemannian universal cover and by $\Gamma=\pi_1(M)$
the group of covering transformations. Then $X$ is a Hadamard
manifold, i.e., a complete simply connected Riemannian manifold
of nonpositive sectional curvature. We shall use the same notation
for a tensor or an open set on $M$ and its lift to $X$.

\subsection{The curvature operator}
Denote by $\nabla$ the Levi-Civita connection. We use the convention
\[
 R(u,v)=[\nabla_u,\nabla_v]-\nabla_{[u,v]},\qquad
 \Rm(u,v,z,w)=\pair{R(u,v)z}{w}.
\]
Let $\cR$ be the symmetric endomorphism of $\Lambda^2 TM$ given by
$\pair{\cR(u\wedge v)}{z\wedge w}=\Rm(u,v,z,w)$.
For any two orthonormal vectors $u,v$, the value of its quadratic
form on $u\wedge v$ is $-K(u,v)$. Denote by $*$ the Hodge star on bivectors.
Then by the Chern--Gauss--Bonnet formula \cite{Ch44} one has
\begin{equation}\label{eq:gb}
  \chi(M)=\int_M e_g\,\dd\vol_g,\qquad
  8\pi^2 e_g=\tr(\cR*\cR*).
\end{equation}
Here $\dd\vol_g$ denotes the Riemannian volume element.
We need some information on the eigenspaces in the equality case.
For the pointwise description of the curvature see
\cite[Lemmas~2.3--2.4]{CRW} and \cite[Lemma~2.1]{KW}.
We include the linear algebra needed to follow the two extreme
eigenlines of $-\Ric$ as the rank changes.

\begin{lemma}\label{lem:e}
At a point of a four-manifold with $K\le0$ one has $e_g\ge0$.
If $e_g=0$, then $\cR$ is positive semidefinite and
$\alpha\wedge\beta=0$ for all $\alpha,\beta\in\operatorname{im}\cR$.
In particular $\rk\cR\le3$.
\end{lemma}
\begin{proof}
The quadratic form of $\cR$ is nonnegative on the zero set of
$\pair{*\alpha}{\alpha}$, since in dimension four this is precisely
the set of decomposable bivectors, including zero. By the
Finsler--Thorpe criterion \cite[Proposition~2.2]{BK}, there is a real
number $a$ such that $S=\cR+a*\ge0$. Put $D=S^{1/2}*S^{1/2}$.
Using $*^2=I$ and the cyclic property of the trace, we have
\[
 8\pi^2 e_g=\tr\big((S*-aI)^2\big)=\tr\big((D-aI)^2\big)\ge0 .
\]
Equality gives $D=aI$ since $D$ is self-adjoint. If $a\ne0$, then
$S$ is invertible and $D$ has the same signature $(3,3)$ as $*$,
which is impossible. Thus $a=0$ and $D=0$. Since
$\operatorname{im}S^{1/2}=\operatorname{im}\cR$, this says precisely
that $\pair{*\alpha}{\beta}=0$ on the image. Hence $\alpha\wedge\beta=0$.
The star maps the image isometrically into its orthogonal
complement, proving the rank bound.
\end{proof}

Since $\chi(M)=0$, formula~\eqref{eq:gb} and Lemma~\ref{lem:e}
give $e_g=0$ everywhere. Denote the eigenvalues of $\cR$ by
$\lambda_1\ge\cdots\ge\lambda_6\ge0$. By \emph{rank} we mean the
rank of $\cR$. We shall use the open sets
\[
 \VV=\{\lambda_1>0\},\qquad U_2=\{\lambda_2>0\},\qquad
 \Omega=\{\lambda_1>\lambda_2\}.
\]
Thus $\VV$ is the nonflat set and $\VV=U_2\cup\Omega$.
Recall that the curvature nullity is
\[
 \N_p=\{u\in T_pM:R(u,x)=0\text{ for all }x\in T_pM\}.
\]
Here $\N_p=\ker\Ric_p$, since $-\Ric_p(u,u)$ is the sum
of the nonnegative quadratic forms of $\cR$ on the bivectors
$u\wedge e_i$ for an orthonormal basis $(e_i)$. The codimension
of $\N_p$ is called the \emph{conullity}. At rank one $\N_p$ is
the orthogonal complement of the plane of any nonzero bivector
in the image.

At a point of $U_2$ take two independent bivectors in the image.
Their planes meet in a line $\R n$ and span a three-space $v^\perp$,
where $n,v$ are unit vectors. Any plane meeting both in nonzero
vectors either contains $n$ or lies in $v^\perp$. A plane satisfying
only the first condition would meet a plane satisfying only the
second in the zero vector. By Lemma~\ref{lem:e} at least one of the following holds.
\[
 \begin{array}{ll}
 \mathrm{I}. & \operatorname{im}\cR\subseteq\Lambda^2 v^\perp,\\[2pt]
 \mathrm{II}.& \operatorname{im}\cR\subseteq n\wedge H,\qquad H=n^\perp .
 \end{array}
\]
Both conditions hold at rank two and exactly one holds at rank
three. Each condition is closed relative to $U_2$, by compactness
of the unit sphere in a local frame. Denote the two open sets of
rank three by $U_{\mathrm I}$ and $U_{\mathrm{II}}$, respectively.

In case I, diagonalize $\cR$ on $\Lambda^2 v^\perp$ by using the
three-dimensional Hodge star to choose an orthonormal frame of
$v^\perp$. The eigenvalues of $-\Ric$ on $v^\perp$ are the three
pairwise sums of $\lambda_1,\lambda_2,\lambda_3$, and $\N=\R v$.
In case II define the endomorphism $T$ of $H$ by
\[
 \pair{Tx}{y}=\Rm(n,x,n,y).
\]
Its eigenvalues are $\lambda_1,\lambda_2,\lambda_3$ and, on
$\R n\oplus H$, we have $-\Ric=(\tr T)\oplus T$.
Thus $\Ric$ is negative definite precisely on $U_{\mathrm{II}}$.
The least eigenvalue of $-\Ric$ in case I and the greatest in
case II are simple, with gap $\lambda_2+\lambda_3\ge\lambda_2$.
Their unit eigenvectors $v$ and $n$, respectively, can be chosen
smoothly in a neighborhood of each point of the corresponding
type. In particular, near any point of rank two both fields are
defined and orthogonal, even where the rank changes.

\subsection{Evolution along a nullity geodesic}
We record the equations we shall use both here and in
Section~\ref{sec:core}. For the nullity foliation and the splitting
tensor see \cite[Theorems~3.1--3.2]{Maltz}, \cite[p.~1322, (4)--(5)]{FZ}
and \cite[Propositions~2.1--2.2, $\kappa=0$]{GG}. The curvature
identity in \eqref{eq:evolution} below is the form of
\cite[(11.2)]{KW} obtained by clearing the inverse.

On an open set of constant nullity dimension let $u$ be a local
section of $\N$ and write $C_u x=-(\nabla_xu)_{\N^\perp}$.
Its restriction to $\N^\perp$ is the splitting tensor. Differentiating
$R(u,\cdot)=0$ and using the second Bianchi identity gives
\[
 (\nabla_uR)(x,y)=R(C_u x,y)+R(x,C_u y).
\]
Applying both sides to another section $w$ of $\N$ gives
$R(x,y)\nabla_u w=0$ for all $x,y$. By the pair symmetry of
curvature, $\nabla_u w\in\N$. Thus the leaves are totally geodesic
and flat.

Along a unit geodesic $\gamma$ of a leaf, use parallel translation
to identify the normal spaces $\N^\perp$. Write $C_t=C_{\dot\gamma(t)}$
on these spaces and $\cR_t$ for the restriction of $\cR$ to their
second exterior powers. Extend $u=\dot\gamma$ locally to a field
parallel along the leaves. For $x$ parallel along $\gamma$,
$[u,x]_{\N^\perp}=C_t x$, so the transverse component of $R(u,x)u=0$
gives $C'_t=C_t^2$. The preceding Bianchi identity gives
\[
 \cR'_t=\cR_t C_t^{[2]},\qquad
 C^{[2]}(x\wedge y)=Cx\wedge y+x\wedge Cy .
\]
Put $P_t=I-tC_0$. Up to the first singularity of $P_t$ or exit
from the open set we have
\begin{equation}\label{eq:evolution}
 C_tP_t=C_0,\qquad \cR_t\circ\Lambda^2P_t=\cR_0 .
\end{equation}
Indeed $C_0P_t^{-1}$ solves the first differential equation.
Thus $P'_t=-C_tP_t$, and differentiation of
$\cR_t(P_t x\wedge P_t y)$ gives zero. At a finite endpoint we
can take limits in the second identity in the parallel frame,
without assuming constant nullity beyond the endpoint.

\subsection{Degeneracy of the Ricci tensor}
In \cite[\S11]{KW} it is assumed that the open set $\{e_g>0\}$
is locally a product of negatively curved surfaces. Here this
set is empty and the set $U_0=\{e_g=0,\ \lambda_2>0\}$ of
\cite[Proposition~11.1]{KW} is precisely $U_2$. We give the
argument for this case, following \cite[\S11]{KW} and
\cite[\S2]{ES}. The point is to prove degeneracy before applying
the splitting theorem on the set of maximal Ricci rank.

A line bundle is called \emph{locally parallel} if it is locally
spanned by a parallel unit field.

\begin{proposition}\label{prop:nullity}
The Ricci tensor is singular everywhere. On $U_2$, $\N$ is a
locally parallel line bundle. Its geodesics are complete in $U_2$
and $\Rm$ is parallel along them.
\end{proposition}
\begin{proof}
We shall prove that $U_{\mathrm{II}}$ is empty. We begin with the
other open set of rank three, since its boundary will enter the
integration below.

\emph{The nullity line on $U_{\mathrm I}$.}
At a point of $U_{\mathrm I}$ take $\dot\gamma(0)=v$ and $C=C_v$.
Since $\cR'_0=\cR_0 C^{[2]}$ is self-adjoint and $\cR_0$ is positive
definite on $\Lambda^2v^\perp$, the map $C^{[2]}$ is self-adjoint
for the inner product $\pair{\cR_0\,\cdot}{\cdot}$. Under the Hodge
identification of $\Lambda^2v^\perp$ with $v^\perp$ it corresponds
to $(\tr C)I-C^*$, where $C^*$ is the adjoint. Indeed, this follows
by differentiating the action on the volume form in three
dimensions. Hence $C$ is diagonalizable over $\R$.

If $C\ne0$, then in one time direction $P_t$ becomes singular
in finite time. The geodesic cannot leave $U_{\mathrm I}$ before
that time. At an earlier endpoint \eqref{eq:evolution} would still
give rank three on the transported $\Lambda^2v^\perp$, and the
point would still be of type I. At the first singular time
$\Lambda^2P_t$ has a nonzero kernel, contrary to the second equality
in \eqref{eq:evolution} and boundedness of the curvature.
Thus $C=0$. Since $\nabla_v v=0$, we have $\nabla v=0$ on
$U_{\mathrm I}$, and also on its relative closure in $U_2$ by the
smooth choice of the least eigenline.

\emph{The vector field on the points of type II.}
Put
\[
 Ax=\nabla_x n\quad (x\in H),\qquad b=\nabla_n n,\qquad W=\cof T ,
\]
where $W$ is the cofactor endomorphism of $T$ on $H$, extended
to the tangent space by $Wn=0$. Write
\[
 m=|b|^2,\qquad h=\pair{Wb}{b},\qquad \Delta=\det T .
\]
For $\epsilon>0$ define on $U_2$
\[
 Z_\epsilon=
 \begin{cases}
 Wb/(\epsilon+m)&\text{at points of type II},\\
 0&\text{on }U_{\mathrm I}.
 \end{cases}
\]
This is independent of the sign of $n$. We set $m,h,\Delta$ and
$W$ equal to zero on $U_{\mathrm I}$.

On $U_{\mathrm{II}}$ we have $A=0$ by Connell, Ruan and Wang
\cite[Lemmas~2.3 and~3.1]{CRW}. Indeed $\Ric$ is negative definite there,
and their unit field $V$ satisfies $2\Ric(V,V)=\Scal$, where
$\Scal$ is the scalar curvature. Since $-\Scal/2=\tr T$ is the
simple largest eigenvalue of $-\Ric$, we have $V=\pm n$.
Their totally geodesic leaves are therefore tangent to $H$.

\emph{Points of rank two.}
At such a point put $Q_0=H\cap v^\perp$ and $c=\pair{b}{v}$.
Since $T$ has kernel $\R v$ in $H$, we have
\begin{equation}\label{eq:cofrank}
 Wb=\det(T|_{Q_0})\,c v .
\end{equation}
At a limit of points of $U_{\mathrm I}$ we have
$c=-\pair{n}{\nabla_n v}=0$ by differentiating $\pair{n}{v}=0$.
At a limit of points of $U_{\mathrm{II}}$ we have $A=0$ by continuity. We claim that
\[
                         cA=0
\]
also in the interior of the rank-two set.

Follow a geodesic of the nullity line with velocity $v$ in this
interior. By \eqref{eq:evolution} the image of $\cR_t$ is fixed
in a parallel frame. The common line of its planes is $\R n$,
so $n$ and the two-plane $Q_0$ are parallel along the geodesic.
In particular $Av=0$. Put $C=C_v$. Since $\cR C^{[2]}$ is
self-adjoint, $C^{[2]}$ preserves the kernel of $\cR$ on
$\Lambda^2v^\perp$, namely $\Lambda^2 Q_0$. Applying $C^{[2]}$
to the wedge of a basis of $Q_0$ gives $C(Q_0)\subseteq Q_0$.
We may thus write
\[
 D=C|_{Q_0},\qquad Cn=cn+a,\quad a\in Q_0,
\]
since $\pair{Cn}{n}=-\pair{\nabla_n v}{n}=c$.
Also $\pair{Ax}{v}=\pair{n}{Cx}=0$ for $x\in Q_0$.
Denote the restrictions of $A$ and $T$ to $Q_0$ by $A^Q$ and $T^Q$.
In the same parallel frame we have
\begin{equation}\label{eq:ranktwo}
 \begin{aligned}
 c_t(1-tc_0)&=c_0,\\
 A_t^Q(I-tD_0)&=A_0^Q,\\
 (1-tc_0)T_t^Q(I-tD_0)&=T_0^Q .
 \end{aligned}
\end{equation}
The first equality is the first equation of \eqref{eq:evolution}
on $v^\perp/Q_0$. For the last equality apply the second equation
to $n\wedge x$, $x\in Q_0$. The term $-ta_0\wedge(I-tD_0)x$ lies
in the kernel. To see the middle equality, vary the initial point
of the flow of $v$ in direction $x\in Q_0$. The Jacobi field $J$
has $J(0)=x$ and $J'(0)=-D_0x$. Since $v$ is in the nullity,
$J(t)=(I-tD_0)x$. Furthermore,
\[
 \nabla_v\nabla_J n=\nabla_J\nabla_v n+R(v,J)n=0.
\]
Thus $A_t^Q J(t)=A_0^Q x$. These computations continue along the
geodesic by choosing the signs of the unit fields continuously.

Suppose $c_0A_0\ne0$. Move from $0$ towards $1/c_0$ until the
first singular time of $(1-tc_0)(I-tD_0)$. This is also the first
singular time of $P_t$ in that direction. If the geodesic left
the rank-two interior earlier, the last equality in
\eqref{eq:ranktwo} would give rank at least two at the endpoint.
The rank is at most two by continuity. Both extreme eigenlines
therefore extend smoothly there. By the first two equalities
both $c$ and $A$ would be nonzero at the endpoint. But every neighborhood of such an endpoint contains points
of rank three, since $U_2$ is open. A sequence of one of the
two types then gives $c=0$ or $A=0$ at the endpoint. This rules out an earlier
exit. At the singular time apply the last equality to a fixed
nonzero vector in the kernel of the limiting multiplier.
The left side tends to zero since $T_t^Q$ stays bounded, whereas
$T_0^Q$ is positive definite. This proves the claim.

Near a rank-two point choose the smooth unit eigenvector $n$
for the largest eigenvalue of $-\Ric$. Using this $n$ to form
$T,b$ and their cofactor expression gives a smooth extension of
$Wb/(\epsilon+m)$ from the type II set. It vanishes on the relative boundary of
$U_{\mathrm I}$ by \eqref{eq:cofrank}. Replacing it by zero in
$U_{\mathrm I}$ gives a locally Lipschitz field on $U_2$. Indeed,
for two nearby points on opposite sides one estimates the smooth
expression up to a boundary point on the joining segment in a
coordinate ball. It follows also from \eqref{eq:cofrank} and
$cA=0$ that on the open set
\[
 U_{\mathrm{II}}\cup\{Z_\epsilon\ne0\}
\]
all points are of type II and $A=0$.

\emph{The divergence.}
On this open set $H$ is integrable and its leaves are totally
geodesic. They are flat by the Gauss equation and the type II
condition. Write the leaves locally as level sets of $s$ and
transport Euclidean coordinates $z$ on one leaf by the flow of
$\partial_s=\nabla s/|\nabla s|^2=f n$, choosing the sign of $n$
accordingly. For tangent vectors $x,y$ to the leaves,
$(\mathcal L_{fn}g)(x,y)=f(\pair{Ax}{y}+\pair{x}{Ay})=0$.
Thus
\[
 g=|\dd z|^2+f(z,s)^2\dd s^2,\qquad
 b=-\frac{\nabla_z f}{f},\qquad T=\frac{\nabla_z^2 f}{f}.
\]
Indeed $[n,\partial_{z_i}]=(\partial_{z_i}\log f)n$ and
$\nabla_{\partial_{z_i}}n=0$, giving the formulas for $b$ and
$R(n,\partial_{z_i})n$.

For a field $Y$ tangent to the leaves we have
$\diver Y=f^{-1}\diver_z(fY)$. Since
\[
 fWb=-f^{-2}\cof(\nabla_z^2 f)\nabla_z f ,
\]
and each column of the cofactor of a Hessian has zero divergence
by commutation of mixed derivatives, we obtain
\[
 \diver(Wb)=2h-\tr(WT)=2h-3\Delta .
\]
Also $\nabla_x b=-Tx+\pair{b}{x}b$ for $x\in H$. Taking $x=Wb$
and using $TW=\Delta I$ gives $(Wb)(m)=2m(h-\Delta)$.
Consequently
\begin{equation}\label{eq:weighted}
 \diver Z_\epsilon
 =\frac{2\epsilon h}{(\epsilon+m)^2}
  -\frac{(3\epsilon+m)\Delta}{(\epsilon+m)^2}.
\end{equation}
This holds throughout $U_{\mathrm{II}}$, even at $b=0$, where the
value is $-3\Delta/\epsilon$. It holds almost everywhere on
$U_2$. In fact, on the remaining set $Z_\epsilon=0$ and
$h=\Delta=0$, and a locally Lipschitz field has derivative zero
at almost every point of its zero set.

\emph{Integration.}
First fix $\epsilon>0$. Let $\eta_\delta$ be the function of
$\lambda_2$ which is zero for $\lambda_2\le\delta$, one for
$\lambda_2\ge2\delta$ and linear in between. The eigenvalues of
$\cR$ are Lipschitz on $M$, by the min--max principle in local
orthonormal frames and compactness. We have
\[
 \norm{W}_{\rm op}\le\lambda_1\lambda_2,\qquad
 |Z_\epsilon|\le\frac{\lambda_1\lambda_2}{2\sqrt\epsilon},
\]
where $\norm{\cdot}_{\rm op}$ denotes the operator norm.
The field $\eta_\delta Z_\epsilon$ extended by zero is Lipschitz
on $M$. Applying the divergence theorem gives
\[
 \left|\int_{U_2}\eta_\delta\diver Z_\epsilon\,\dd\vol_g\right|
 \le \int_{U_2}|\nabla\eta_\delta|\,|Z_\epsilon|\,\dd\vol_g
 \le \frac{C}{\sqrt\epsilon}\,
       \vol_g\{\delta<\lambda_2<2\delta\}\longrightarrow0
\]
as $\delta\downarrow0$, with $C$ independent of $\delta,\epsilon$.
The characteristic functions of the indicated sets tend to zero
at every point. Since $0\le h\le\norm{W}_{\rm op}m$ and
$(3\epsilon+m)/(\epsilon+m)^2\le3/\epsilon$, the right hand side
of \eqref{eq:weighted} is bounded for fixed $\epsilon$. Hence its
integral over $U_2$ is zero.

Now for $0<\epsilon\le1$ we have
\[
 0\le\int_{U_2}\frac{\Delta}{1+m}\,\dd\vol_g
 \le\int_{U_2}\frac{(3\epsilon+m)\Delta}{(\epsilon+m)^2}\,\dd\vol_g
 =\int_{U_2}\frac{2\epsilon h}{(\epsilon+m)^2}\,\dd\vol_g .
\]
The last integrand tends to zero everywhere, including at $m=0$,
and is bounded by $\norm{W}_{\rm op}/2$. Dominated convergence
gives the vanishing of the first integral. Since $\Delta>0$ on
the open set $U_{\mathrm{II}}$, this set is empty.

It follows that $\Ric$ is singular everywhere. If $U_2$ is
nonempty, it is precisely the set where $\Ric$ attains its maximum
rank three. The metric is complete, has finite volume and has
bounded nonpositive sectional curvature. By Guler and Zheng
\cite[Theorem~1 and Corollary~2a]{GZ}, the universal cover of each
component of $U_2$ is isometric to $\R\times N^3$, where $N^3$ has
negative definite Ricci tensor. See also \cite[Theorem~13]{Brooks}.
The line factor is the nullity. Its lines are complete in the
component and translations in this factor preserve the curvature
tensor and act by parallel translation along the lines.
\end{proof}

The following example illustrates why the pointwise argument
alone cannot give the degeneracy of $\Ric$.
On $\R^3_z\times\R_s$ take $g=|\dd z|^2+f^2\dd s^2$ with
$f=1+|z|^2/2$. Then $\cR$ vanishes on horizontal bivectors and
$T=f^{-1}I$. Thus $K\le0$ and $e_g=0$, while in an orthonormal
frame beginning with $f^{-1}\partial_s$ we have
$-\Ric=f^{-1}\operatorname{diag}(3,1,1,1)$.

\section{A strip along a nullity geodesic}\label{sec:local}

On $\Omega=\{\lambda_1>\lambda_2\}$ choose locally a smooth unit
eigenbivector $\alpha$ for $\lambda_1$. By Lemma~\ref{lem:e} it is
simple. Denote by $E$ the orthogonal complement of its plane.
This smooth two-plane field contains $\N$ and agrees with it at
rank one.

\begin{lemma}\label{lem:E}
The distribution $E$ has intrinsically flat integral surfaces.
At every point of curvature rank one their second fundamental
form vanishes.
\end{lemma}
\begin{proof}
Fix a point of rank one. For $b,c\in\ker\cR$ and any $Z$ one has
\[
             \pair{(\nabla_Z\cR)b}{c}=0 .
\]
Indeed, extend $b$ by parallel translation along a curve with
initial velocity $Z$. The nonnegative function $\pair{\cR b}{b}$
has a minimum at the point. Now polarize.

Write $\alpha=x\wedge y$ at this point. For $u,w\in E$ and any $z$,
the second Bianchi identity gives
\[
 (\nabla_u\Rm)(x,y,w,z)
 =-(\nabla_x\Rm)(y,u,w,z)-(\nabla_y\Rm)(u,x,w,z)=0,
\]
since both bivectors in each term on the right belong to the
kernel. Differentiating $\cR\alpha=\lambda_1\alpha$ and pairing
with $w\wedge z$ gives $\lambda_1\pair{\nabla_u\alpha}{w\wedge z}=0$.
Since the bivectors $w\wedge z$ span $\alpha^\perp$ and $|\alpha|=1$,
we have $\nabla_u\alpha=0$. Differentiating $\iota_w\alpha=0$
for a section $w$ of $E$ now gives $\nabla_u w\in E$ at every
rank-one point, including points where the rank changes. Here
$\iota_w$ denotes contraction using the metric.

On $U_2\cap\Omega$ a local parallel unit section $v$ of $\N$ has
an isometric flow preserving $E$. Hence $[v,w]\in E$ for every
section $w$ of $E$. As $E$ has dimension two, this proves the
Frobenius condition there, and the preceding computation proves
it elsewhere. The leaves are flat on $U_2\cap\Omega$ since $v$
is parallel. At rank one this follows from the Gauss equation.
\end{proof}

The transverse arc in \cite[Lemma~5.1]{ES} is obtained along a
product line. We give a version requiring only a lower bound on
$\lambda_1$ along a rank-one nullity geodesic.

\begin{proposition}\label{prop:strips}
Let $\ell:\R\to X$ be a unit geodesic tangent to $\N$ with
$\lambda_2=0$ and $\inf_{\ell}\lambda_1>0$. There is a smooth map
$\Psi:(-\delta,\delta)\times\R\to\Omega$ with $\Psi(0,t)=\ell(t)$
which is a local isometry into a leaf of $E$. Each curve
$t\mapsto\Psi(s,t)$ is a geodesic of $X$ tangent to $\N$.
\end{proposition}
\begin{proof}
In the leaf $L$ containing $\ell$ take a parallel unit vector
$w(t)$ perpendicular to $\dot\ell(t)$ and put
\[
                  \Psi(s,t)=\exp^L_{\ell(t)}(s w(t)).
\]
The gap $\lambda_1-\lambda_2$ along $\ell$ is bounded below by a
positive constant. Thus the projected initial data lie in a compact
subset of the unit bundle of $E$ over $\Omega$ in $M$. Smoothness
of the leaf geodesic equation gives one $\delta>0$ for all $t$.
For fixed $t$, the Jacobi field $\partial_t\Psi$ along the
$s$-geodesic has initial value $\dot\ell(t)$ and initial covariant
derivative $\nabla^L_{\dot\ell}w=0$. By flatness it stays parallel
and perpendicular to $\partial_s\Psi$. Hence $\Psi$ is a local
isometry.

Call the curves $s=\mathrm{const.}$ vertical. Fix any $(s,t)$ with
$\Psi(s,t)\in U_2$. By Proposition~\ref{prop:nullity} the nullity
geodesic through $\Psi(s,t)$ is complete and stays in
$U_2\cap\Omega$, since $\Rm$ is parallel along it. It is also a geodesic of $L$.
Pull its velocity back by $\dd\Psi_{(s,t)}$. If this vector were
not vertical, the straight segment in one of its two directions
would reach $s=0$ in finite time. Its image would be the corresponding
nullity segment by uniqueness of the leaf geodesic, putting a point
of $U_2$ on $\ell$. No global injectivity of $\Psi$ is needed. Thus the vertical curves are ambient geodesics tangent
to $\N$ wherever they meet $U_2$. At the remaining points their
ambient acceleration vanishes by Lemma~\ref{lem:E}, and $E=\N$.
\end{proof}

\section{Parallel sets and convex hulls}\label{sec:geom}

Write $d$ for the distance in $X$ and $\log_p$ for the inverse of $\exp_p$.
The closed convex hull $\hull A$ of $A$ is the intersection of all closed
geodesically convex sets containing $A$. A $k$-flat is the image
of an isometric embedding of Euclidean $k$-space into $X$. It is
totally geodesic. We call $1$-flats lines and $2$-flats planes.
A point is a $0$-flat.

Two flats are parallel if their Hausdorff distance is finite.
A $j$-dimensional direction is a parallelism class of $j$-flats.
A flat carries the direction if it contains a representative.
Thus nonparallel flats may share a direction. For a $k$-flat $D$
in a closed convex set $B\subseteq X$ put
\[
 P_B(D)=\bigcup\{D'\subseteq B:D'\text{ is a $k$-flat parallel to }D\}.
\]
We shall use the following facts.

\begin{lemma}[{\cite[\S2.3.3, (9), Flat Strip Lemma~2.3.5 and Lemma~2.3.8]{KL}}]\label{lem:parallel}
The set $P_X(D)$ is closed and convex and splits isometrically as
$D\times Y$, with the parallel copies of $D$ as slices.
If the distance from a flat $F$ to a closed convex set is constant,
say $a$, the nearest point projection maps $F$ isometrically onto
a flat in the set. The joining segments fill a Euclidean slab
$F\times[0,a]$. The projections of a flat in a metric product of
Hadamard spaces to the two factors are flats, possibly points.
\end{lemma}

A Hadamard space is a complete geodesic metric space satisfying
the $\mathrm{CAT}(0)$ comparison inequality. Examples are $X$ and its closed
convex subsets. Distance to a nonempty closed convex set is
convex along geodesics. If bounded above on a flat, it is constant
there, by restriction to lines. Thus the flat has a parallel copy
in the set by the preceding lemma.

The same splitting holds for $P_B(D)$, since the slices in $B$ correspond
to a closed convex subset of $Y$ by convexity of $B$. Indeed, join
points with the same first coordinate in two such slices and
then vary this coordinate. We obtain all the slices over the
joining segment of parameters. Similarly, the closed convex hull
of whole slices is the product of $D$ with the closed convex hull
of their parameters in $Y$. For one inclusion take the hull in
each transverse slice separately. The reverse inclusion follows
from convexity of the product.

Write $\inter C$ for the interior in $X$. A nonempty closed convex set $C$
has a dense totally geodesic relative interior $\relint C$ of dimension
$\dim C$ (see \cite[Theorem~1.6]{CG}, \cite[Lemma~1]{Poor}). For $p\in\relint C$, $C$ lies in the smooth disk $\exp_p(T_p\operatorname{relint}C)$ with the induced
metric. Its second fundamental form vanishes along $C$ by continuity.
For a product factor we take interior relative to its disk.
The relative boundary $\partial C=C\setminus\relint C$ is locally a Lipschitz graph. Joining
nearby boundary points to a fixed relative interior ball gives
uniform interior cones. In disk coordinates slightly narrower
cones have a common axis. Lines in this direction cross the
boundary only once, and differences of nearby boundary points lie
outside both opposite cones, giving the slope bound. Thus boundary
components are locally finite. At $q\in\partial C$ an outward supporting normal
is a unit vector tangent to the disk with $\pair{\nu}{\log_q z}\le0$ for all $z\in C$. Join
nearest points to points in the disk outside the set tending to $q$.
Both ends lie in the disk, so limits of the initial unit vectors
are tangent to it and satisfy the inequality by first variation.

The open segment from a relative interior point to any point
of $C$ lies in the relative interior, by contracting a relative
interior ball toward the other endpoint and applying invariance
of domain. Thus a complete line in $C$ meeting the relative
boundary lies in it. By closedness and invariance of domain a
$3$-flat in the boundary of a full-dimensional convex set is a
whole boundary component.

Identify the second factor of $D\times Y$ with a closed convex slice in $X$.
Its product with $D$ has relative interior $D\times\relint Y$ in exponential
coordinates. There the product is Riemannian by Myers and Steenrod
\cite{MS}. A constant unit field $e$ on $D$ is given at $(z,y)$ by $\log_{(z,y)}(z+e,y)$, so extends
continuously to the boundary. If the product has interior in $X$,
the field lies in the nullity and $\Rm$ is parallel along its lines,
also at the boundary. In fact, on each compact time interval a
boundary line is the limit of interior product lines with their
unit tangents. Parallel translation depends continuously on these
initial data.

For later use we give two variants of the convex hull argument
of Leeb and Scott \cite[proof of Lemma~3.3]{LS} in dimension two. In (i) we do not assume
that the generating flats are periodic. In (ii) the generating
set is a single boundary component.

\begin{lemma}\label{lem:hull2}
Suppose $C=\R^2\times Y\subset X$ has interior and is the closed convex hull
of a union of whole $\R^2$-slices.
\begin{enumerate}[label=(\roman*),leftmargin=2em]
\item If the generating set is a union of $\R^2\times\ell$ for complete
geodesics $\ell\subset Y$, all boundary components of $C$ are $3$-flats.
\item If the generating set is a boundary component, all other boundary
components of $C$ are $3$-flats.
\end{enumerate}
\end{lemma}
\begin{proof}
Work in $Y$. If the boundary curve in question fails to be locally geodesic,
take, in a small graph chart, two points of it joined by a chord
which is not contained in the boundary. Such a chord exists since
otherwise every sufficiently short arc would be the unique segment
between its endpoints. By shortening the arc we may keep the chord
inside the chart. An interior point of the chord is in $\relint Y$,
so its entire open segment is there. The arc and the chord cut off a bounded cap,
chosen disjoint from the generating component in case (ii).
Removing the cap but keeping the chord leaves a closed convex set.
A segment with endpoints in the remainder entering the cap would have
to meet the chord twice, contrary to geodesic uniqueness. In case (i)
no complete generating geodesic enters the cap for the same reason,
since it must exit in both directions. This contradicts the hull property.
Each curve in question is therefore locally geodesic. It has no
endpoints, and closedness makes it complete. Since $X$ is Hadamard,
it is a line.
\end{proof}

We adapt the large disk argument of Hruska and Kleiner \cite[proof of Lemma~5.1.6, Steps~1--2]{HK} to flats
of possibly different dimensions. For hypersurfaces see also \cite[proof of Lemma~5.4]{KW}.
Convergence of flats on compact sets means smooth convergence
via convergent tangent frames in $X$. The distance functions converge
locally uniformly. Indeed, bounded base points keep nearest points
to a compact set bounded. Taking limits gives the lower bound,
and approximating a nearest point on the limit flat gives the upper
bound. All these functions have Lipschitz constant one.

\begin{lemma}\label{lem:disk}
Let $G$ preserve a closed convex set $B\subseteq X$ and act cocompactly
on it by ambient isometries. Suppose $F_i,K_i\subseteq B$ are flats of
dimensions $k\ge2$ and $m$, respectively. Assume that the distance to
$K_i$ on some disks in $F_i$ of radii tending to infinity is at most $b$,
but $\sup_{F_i}\dist(\cdot,K_i)>r>b$. After applying common translations
$g_i\in G$ and taking a subsequence the flats converge on compact sets
to $F,K\subseteq B$, and $F$ contains a $(k-1)$-flat at constant distance
$r$ from $K$.
\end{lemma}
\begin{proof}
Enlarge each disk concentrically until the maximum distance to
the other flat is $r$, attained at a boundary point $p_i$ by convexity.
Translate $p_i$ into a fixed compact set and take the inward
radial unit vector as the first vector in a frame of $F_i$ at $p_i$.
Taking limits of these frames and of frames at the nearest points
on $K_i$ gives convergence by the exponential map. With $p_i$ as base point, the disks converge
to a half-space on which the distance to $K$ is at most $r$. On its bounding
hyperplane the distance is convex and bounded, hence constant
with value $r$ at the base point.
\end{proof}

If $X$ is nonflat, the orbit of a nonflat point is coarsely dense,
i.e., within a fixed distance of every point. Thus flat balls
have bounded radii. The slabs between parallel $3$-flats consequently
have bounded widths. We assume $X$ nonflat
until the proof of Theorem~\ref{thm:pieces}.

\section{Cutting along periodic 3-flats}\label{sec:cut}

Call a $3$-flat \emph{periodic} if its stabilizer in $\Gamma$ acts
cocompactly on it. In the construction of Leeb and Scott \cite[\S3]{LS}
we make two changes. We cut at both ends of a parallel family
and consider only periodic $3$-flats $H$ satisfying
\begin{equation}\label{eq:wall}
 \text{No $3$-flat in $X$ meets $H$ transversely.}
\end{equation}
We call a flat satisfying \eqref{eq:wall} \emph{uncrossed}, as in \cite[\S5]{KW}.
Here even a nonperiodic crossing is excluded, as will be needed
when taking limits.

The parallel set $P_X(H)$ is the product of $H$ and a bounded closed
interval, which may reduce to a point. Note that \eqref{eq:wall} holds for
every parallel copy. In fact, a geodesic meeting one slice
transversally continues as a straight line across the slab and
meets every other slice. Moreover, a subgroup of index at most
two in the stabilizer preserves every slice and acts cocompactly
on it.

First take the middle slice of each family as in \cite[Definition~3.6]{LS}. The distinct
images are disjoint closed embedded totally geodesic hypersurfaces,
since intersecting $3$-flats coincide or meet transversally.
If two images are parallel in the sense of Leeb and Scott, suitable
lifts bound a Euclidean slab and give the same orbit of parallel
classes. Thus there are finitely many orbits by \cite[Proposition~2.4]{LS}.

Take both end slices, once if they agree. Tubular neighborhoods
of their finitely many disjoint compact images give uniform
positive separation of the lifts, hence local finiteness.
Let $B$ be the closure of a complementary component in $X$ and $\Gamma_B$
its stabilizer. In exponential coordinates based on a $3$-flat
the flat is a hyperplane and separates $X$. Each side is convex,
since a geodesic meeting the flat twice lies in it. Thus $B$ is
closed, convex and full-dimensional with boundary a union of
disjoint $3$-flats. The covering extends over the cut piece,
since the two local sides lift to the half-collars of the
completion even at a one-sided hypersurface. By convexity of $B$
the covering is universal. Its group $\Gamma_B=\{\gamma\in\Gamma:\gamma B=B\}$ acts cocompactly on $B$.

Say $B$ \emph{splits} if $B$ is isometric to $\R\times B'$. For each
selected parallel class of periodic uncrossed $3$-flats with
$P_X(H)=H\times[a,b]$, $a<b$, the entire closed slab $P_X(H)$
is a lifted piece and splits. Indeed no cutting flat crosses its
ends, and a $3$-flat contained in the slab is a slice since its
interval coordinate is bounded and affine. Only the two end
slices of this family are cut. In any other piece no $3$-flat is
parallel to a boundary component and distinct from it. A piece
with flat interior also splits. In exponential coordinates at
an interior point the Jacobi fields vanishing there are linear
in a parallel frame on each radial segment. Thus the inverse
exponential map is a local isometry taking segments to straight
segments, up to the boundary by continuity. Its image is a closed
Euclidean convex domain bounded by disjoint, hence parallel,
affine hyperplanes.

We shall use the convex hull and intersection arguments of \cite[Lemmas~3.3--3.4 and Proposition~3.5]{LS}.
There the common direction is obtained from a group of covering
transformations. For the periodicity argument on the whole
universal cover, see also \cite[Lemmas~5.2--5.4]{KW}. In the following proposition the flats
lie in a single piece and need not be periodic. We shall obtain
the required translations by considering the nonflat points in
the interior of their convex hull.

\begin{proposition}\label{prop:3wall}
If $B$ does not split, every $3$-flat in $B$ is a boundary component,
and distinct boundary components share no two-dimensional direction.
\end{proposition}
\begin{proof}
\emph{Step 1.}
Suppose two nonparallel $3$-flats in $B$ share a two-dimensional direction
$D$, also denoted by a representative plane. Put
\[
 C=\hull\bigcup\{H\subset B:H\text{ is a $3$-flat containing a plane parallel to }D\}.
\]
Every such $H$ is saturated by the $D$-slices. Thus $C=\R^2\times Y$
has interior, since $Y$ contains two nonparallel complete lines.
The interior of $Y$ cannot be flat. Otherwise $Y$ is a closed Euclidean
convex domain containing two nonparallel complete lines and thus all
of $\R^2$, giving $X=\R^4$. As $B$ does not split, $C\ne B$.
By Lemma~\ref{lem:hull2}, the boundary components of $C$ are $3$-flats.
Join an interior point of the hull to an interior point of the piece
outside the hull. At the first exit we obtain a component $H_0$
meeting $\inter B$. It cannot cross a cutting flat, and tangency
would imply coincidence. Thus it lies entirely in $\inter B$.

We verify \eqref{eq:wall} for $H_0$, adapting
\cite[Lemma~3.4]{LS} without presupposing periodicity of $D$.
A $3$-flat $K$ crossing $H_0$ lies in $B$, since it cannot cross its boundary.
If its tangent space at the crossing contains the $\R^2$ directions,
then $K$ contains a whole slice. By definition $K\subset C$, which is
impossible at a transverse crossing of $H_0$.

Otherwise $K$ is transverse to the plane slice at the crossing.
The same holds for a nearby interior slice by smooth convergence
of the slices on compact sets. Join its parameter to a point of
negative curvature in $\inter Y$. At the intersection with the
interior slice, $TK$ projects onto $TY$. Lift the initial velocity
of the joining segment to $TK$. The resulting geodesic stays in
$K$ and is straight in the Euclidean slab over the segment.
Since both $TK$ and the slice directions are parallel along it,
the projection is still onto at the other end. Two vectors of
$TK$ projecting to a basis there have strictly negative curvature
numerator in the product, contrary to flatness of $K$.

\emph{Step 2.} We prove that $H_0$ is periodic. We first use the
return argument of \cite[proof of Lemma~5.2]{KW}. Let
$G=\{\gamma\in\Gamma_B:\gamma D\parallel D\}$.
It preserves $C$ and its product decomposition, since nearest projection
between the parallel slices identifies their Euclidean coordinates.
If two translates of $C$ have interiors meeting at a nonflat point,
both $\R^2$ directions there equal the Ricci kernel. By uniqueness of the
flat with prescribed tangent plane the corresponding slices agree. Thus
\begin{equation}\label{eq:return}
 \inter(\gamma C)\cap\inter(\gamma'C)\cap\VV\ne\varnothing
 \quad\Longrightarrow\quad(\gamma')^{-1}\gamma\in G
 \qquad(\gamma,\gamma'\in\Gamma_B).
\end{equation}

If $\partial C$ is connected, $C$ is a closed half-space in $X$, since its
interior is open and closed on one side of the boundary.
Along an inward normal ray the distance to the boundary is
unbounded. The orbit of a nonflat point under the full deck
group is coarsely dense, so we can take nonflat $p_i\in C$ with $d(p_i,\partial C)\to\infty$.
Choose $\gamma_i\in\Gamma_B$ taking them into a fixed compact set. For large $i,j$,
the interiors of $\gamma_i C,\gamma_j C$ meet at $\gamma_i p_i$. By \eqref{eq:return} the translates coincide,
whereas the distance to their common boundary is bounded on
the compact set. This is impossible.

Thus $\partial Y$ contains at least two boundary lines. They cannot be
parallel, since the slab between the corresponding boundary
components would equal $C$ by convexity and separation. The image
of $G$ in $\operatorname{Isom}(Y)$ is discrete. Indeed, by local finiteness isometries
near the identity preserve each of two fixed boundary lines
and its orientation. A nontrivial translation on one forces
one on the other, since corresponding orbits are equidistant.
But the two orbits would then be coarsely dense in their lines,
giving parallelism. Hence both lines are fixed pointwise, as
is their hull which has interior. By uniqueness of continuation
of segments in $X$ the isometry is the identity.

Take $y_0\in\inter Y$ of nonzero curvature. The kernel $G_0$ of the action on $Y$
acts cocompactly on $\R^2\times\{y_0\}$. Indeed, given $p_i=(z_i,y_0)$, choose $\gamma_i\in\Gamma_B$ so that $\gamma_i p_i$
converges on a subsequence. A ball of fixed radius about each
$p_i$ lies in $\inter C\cap\VV$. By \eqref{eq:return}, for fixed large $j$ we have $\gamma_j^{-1}\gamma_i\in G$ for all large $i$.
Their $Y$ components move $y_0$ a bounded distance. By properness of
$Y$ these components form a relatively compact set, hence a finite
one by discreteness. Pass to a subsequence with common component
and multiply by the inverse of one member on the left. Elements
of $G_0$ thus bring the subsequence of $p_i$ into a bounded set. This
excludes points arbitrarily far from a fixed kernel orbit.

The action of $G_0$ on the slice is proper and faithful, since the
deck action on $X$ is proper and free. Its orientation preserving
subgroup $\Lambda$ on the slice has index at most two. A nontrivial
rotation in the Euclidean plane would fix a point. Hence $\Lambda$
is a discrete cocompact translation group, so $\Lambda\cong\Z^2$.
Every point of $C$ lies on an axis of every nonidentity element of
$\Lambda$. Thus $C$ lies in the common minimum displacement set
$\operatorname{Min}_B(\Lambda)$ in $B$.

The centralizer of $\Lambda$ in $\Gamma_B$ preserves the parallel
class of $D$. Indeed, if $h$ centralizes $\Lambda$ and $x$ belongs
to a slice, then $d(h\lambda x,\lambda x)=d(hx,x)$ for all
$\lambda\in\Lambda$, and $\Lambda x$ is coarsely dense in the slice.
Thus the slice and its image are at finite Hausdorff distance.
Hence the centralizer preserves $C$. By \cite[Lemma~1.1]{LS} it
acts cocompactly on $\operatorname{Min}_B(\Lambda)$ and thus on
its closed invariant subset $C$. Indeed, the intersection of this
subset with a compact set meeting all orbits still meets all
orbits in the subset. The boundary components of $C$
form a locally finite invariant family of flats. Each has cocompact
stabilizer by \cite[Lemma~3.1.2]{HK}. In particular $H_0$ is periodic and satisfies
\eqref{eq:wall}. Thus it is a cutting face or lies in a slab piece,
contrary to $H_0\subset\inter B$ and nonsplitting.

\emph{Step 3.} We have shown that two $3$-flats in $B$ sharing a
two-dimensional direction must be parallel. Their parallel classes are
locally finite. Otherwise there are $3$-flats $H_i$ of distinct classes
converging to a $3$-flat $H$. Discard a possible term parallel to $H$.
There are arbitrarily large disks of $H$ at distance less than one from
$H_i$, whereas this distance is unbounded on all of $H$ by nearest
projection and equality of dimensions. In Lemma~\ref{lem:disk} take $r$
larger than both one and the uniform width bound for parallel $3$-flats.
In the limit we obtain a plane in the first flat at constant distance
$r$ from the second. Its projection is a parallel plane in the second
flat. The two limit flats thus share a two-dimensional direction.
By Steps 1 and 2 they are parallel, so their width is the value of
the distance function on this plane, a contradiction.

The middle slices of $P_B(H)$ form a locally finite $\Gamma_B$-invariant family.
By \cite[Lemma~3.1.2]{HK} each has cocompact stabilizer in the group preserving the piece.
A subgroup of index at most two fixes the interval pointwise,
so every $H$ is periodic. A transverse crossing of an interior
$3$-flat by another $3$-flat would occur in $B$ and give a common
plane by exponentiating the tangent intersection. Steps 1 and 2
exclude this. Hence any interior flat of codimension one satisfies \eqref{eq:wall},
contrary to the choice of cuts. Distinct boundary components
are not parallel since we have removed the intervening slabs.
\end{proof}

\section{Developing the boundary of a three-dimensional convex set}\label{sec:develop}

We shall apply the following result of Jonker and Norman to the
boundary of a convex set of dimension three. Recall that an
immersion is \emph{locally convex} if it maps a neighborhood of
each point homeomorphically onto an open part of the boundary of
a convex body. The length of a path is measured on its image.

\begin{proposition}[{\cite[proof of Proposition~3, pp.~536--537]{JN}}]\label{prop:jn}
Let a connected topological surface without boundary be immersed
in $\R^3$ as a locally convex surface, complete in its induced length
metric. Suppose each point is interior to a local straight segment
on the surface. There is a fixed direction in $\R^3$ such that through
each point of the surface there passes a complete line mapped onto a
line in this direction.
\end{proposition}

For a simply connected smooth hypersurface in a Hadamard manifold
of dimension at least three, Ghomi \cite[Proposition~2.1]{Ghomi} obtained an isometric immersion
into Euclidean space when the ambient sectional curvature vanishes
on tangent two-planes. Under this curvature condition Ghomi,
Hoisington, Raffaelli and Stavroulakis obtained a convex isometric
embedding of a compact convex $C^1$ surface in a Hadamard three-manifold
into $\R^3$ (see \cite[Proposition~3.1 and \S\S3.1--3.3]{GHRS}). We need a development for a possibly noncompact
Lipschitz boundary. A third order estimate will give local convexity.

Let $Q$ be a three-dimensional closed convex subset of $X$. For $p\in\relint Q$
give $N=\exp_p(T_p\relint Q)$ the induced metric as in Section~\ref{sec:geom} and denote its curvature
by $R^N$. Give a component $S$ of $\partial Q$ the intrinsic length metric of paths
in $S$. Curvature and Hessians below are taken in $N$. No curvature
condition is imposed on $N$ outside $Q$.

\begin{lemma}\label{lem:develop}
Assume the following two conditions hold along $S$.
\begin{enumerate}[label=(\roman*),leftmargin=2em]
\item At almost every point $q$ of $S$ with respect to surface area,
$R^N(a,b)=0$ on $T_qN$ for all $a,b\in T_qS$.
\item There is no smooth function $f$ with positive definite Hessian on
a neighborhood of a point of $S$ whose restriction to $Q$ attains a
strict local maximum at that point.
\end{enumerate}
Then $S$ is a union of mutually parallel complete geodesics of $X$.
\end{lemma}
\begin{proof}
\emph{Development.} Following the local construction in
\cite[proof of Proposition~6.1]{ES}, use the connection
\[
 {\mathcal D}_u(V,a)=(\nabla^N_u V+a u,u(a))
              \quad\text{on } TN\oplus\R .
\]
Since $\nabla^N$ is torsion free, the curvature of $\mathcal D$ in directions $u,w$
is $(V,a)\mapsto(R^N(u,w)V,0)$. This one connection will give
both a parallel frame and the development.

We verify local path independence on $S$. Write a small patch
as a Lipschitz graph $b$ over a square in local coordinates.
On a smaller closed square take smooth convolutions $b_j$.
They are uniformly Lipschitz and converge to $b$ uniformly and
in $W^{1,2}$. Thus for the curvature $\mathcal R_j$ of
$b_j^*\mathcal D$ we have
\[
 \int |\mathcal R_j(\partial_1,\partial_2)|\,\dd x\,\dd y\longrightarrow0 .
\]
Indeed, in a fixed smooth trivialization the coefficients of
the ambient curvature $R^{\mathcal D}$ evaluated at $b_j$ converge
uniformly to those evaluated at $b$. The products of the first
derivatives of $b_j$ converge in $L^1$ by the $W^{1,2}$
convergence. Thus the pulled-back curvature forms converge in
$L^1$ to $b^*R^{\mathcal D}$, which vanishes almost everywhere by (i).

For a coordinate rectangle, carry a frame along the bottom edge
and then up each vertical segment. Denoting a transported vector
by $W$ and writing $D_i$ for the pulled-back derivatives, we have
\[
 D_2D_1W=\mathcal R_j(\partial_2,\partial_1)W,\qquad
 D_1W=0\quad\text{on the bottom edge}.
\]
Integrate first vertically, then along the top edge. Comparing
with transport along the top gives a bound for the deviation of
boundary transport from the identity by a constant times the
curvature integral over the rectangle. Here $\mathcal D$ need
not preserve a metric. On a compact coordinate neighborhood the
linear transport equation bounds transport and its inverse along
a path of length $l$ by $\exp(Cl)$ in a fixed trivialization.
The lengths of all the paths just used are uniformly bounded by
the Lipschitz bounds for $b_j$.

To pass to the original graph, let $c,\tilde c$ be uniformly close
Lipschitz paths in a relatively compact convex normal neighborhood
in $N$, parametrized on $[0,1]$, with $\ell(c)+\ell(\tilde c)\le L$, where $\ell$ denotes
length. Join corresponding points by short geodesics and identify
the fibers at the two pairs of endpoints by transport along these
geodesics. For the resulting transport maps we have
\begin{equation*}
 \norm{P_c-P_{\tilde c}}_{\rm op}
 \le C_L\sup_t d_N(c(t),\tilde c(t))\,\big(\ell(c)+\ell(\tilde c)\big),
\end{equation*}
where $d_N$ is the distance in $N$. Indeed, for smooth paths the
same integration on the joining strip bounds the difference by
$C_L$ times its area, since the ambient curvature is bounded.
The velocity across the strip has norm $d_N(c(t),\tilde c(t))$.
By smooth dependence on the endpoints the other velocity is
bounded by $C(|\dot c(t)|+|\dot{\tilde c}(t)|)$. This gives the
estimate and bounds the lengths of the intermediate paths.
For Lipschitz paths approximate in $W^{1,1}$ and use continuous
dependence in the linear transport equation.

Applying this estimate to the boundary paths of corresponding
rectangles on $b_j$ and $b$ shows that every coordinate rectangle
on the graph has trivial transport. Interchanging horizontal and
vertical steps gives path independence on coordinate polygons.
Subdivide a rectifiable path parametrized by arc length and replace
each subarc in the parameter square by two coordinate segments
with the same endpoints. The resulting paths on the graph converge
uniformly and their lengths are bounded by a fixed multiple of the
original length, since the graph chart is bi-Lipschitz. The estimate
therefore proves local path independence.

Transport from a fixed point in each graph chart gives a parallel
frame. On every connected component of an overlap the change
of frame is constant. Subdividing a homotopy square into small
rectangles, each mapped into one chart, shows that continuation
of frames is homotopy invariant. We thus have a parallel frame
on the universal cover $\widehat S$. Identify the tangent space of
$N$ at a base point with $\R^3$. Transport to
this base point has the form
\[
 (V,a)\longmapsto (J_qV+a\Phi(q),a),\qquad
 J_q:T_qN\longrightarrow\R^3 .
\]
Here we use $q\in\widehat S$ also for its projection. The maps
$J_q$ are parallel isometries, and $J,\Phi$ are locally Lipschitz
by transport along short graph paths. Since
$\mathcal D_u(0,1)=(u,0)$, along every Lipschitz path $c$ we have
$(\Phi\circ c)'=J_c\dot c$ almost everywhere. Thus $\Phi$ preserves
lengths.

\emph{Local convexity.} We claim that for nearby points $q,z$ of
a graph chart,
\begin{equation}\label{eq:cubic}
 \Phi(z)-\Phi(q)=J_q\log_q z+O(d(q,z)^3).
\end{equation}
Here $d$ is the ambient distance. The segment joining the two
points lies in $Q$, so the logarithms in the disk and in $X$ agree.
Join the points on the graph by a path of length $O(d(q,z))$. In normal
coordinates at $q$ the Christoffel symbols along this path are
$O(d(q,z))$. Thus the parallel frame varies by $O(d(q,z)^2)$. Integrating the
velocity along the path gives \eqref{eq:cubic} with a locally uniform constant.

Take normal coordinates at the chart center with vertical axis
in the inward cone, and identify all axes there by the frame.
In graph parameters the horizontal projection of $\Phi$ differs from
the identity by a map of Lipschitz constant less than $1/2$ after
shrinking. Indeed, integrating $\dd\Phi=J\,\dd b$ along parameter segments bounds
this constant by the Lipschitz constant of the graph map times
the maximum deviation of the frame matrix from the identity.
The projection is thus bi-Lipschitz with open image by invariance
of domain. The developed graph has uniformly bounded slope.
By the interior cone condition all outward supporting unit normals
carried by $J$ have vertical component less than $-c<0$.

Write the new graph as $(x,u(x))$. Apply the original support inequality
at the point over $x$ to both points over $x\pm h$. In the sum, horizontal
increments cancel. By \eqref{eq:cubic} and the bound on the vertical component,
\[
 u(x+h)+u(x-h)-2u(x)\ge -C|h|^3.
\]
For a unit vector $\theta$ take $h=t\theta$, divide by $t^2$ and
let $t\to0$ in the sense of distributions. This gives
$\partial_\theta^2u\ge0$. Convolution on smaller disks gives smooth
convex functions converging locally uniformly to $u$. Hence $u$ is
convex and $\Phi$ is a locally convex immersion.

\emph{Excluding extreme points.} Suppose a graph point is extreme
in the epigraph, i.e., interior to no nontrivial segment in it.
Intersect the epigraph with a small closed ball about this point.
The convex hull of the part outside a smaller open ball is compact
and misses the point by extremality. For a strictly separating
affine functional $\ell$ and small $\epsilon>0$, the maximum of $\ell(z)+\epsilon|z|^2$ is attained
inside the smaller ball, necessarily on the graph, say at $\Phi(q)$.
Expansion there gives, for a nonzero outward normal $a$,
\[
 \pair{a}{\Phi(z)-\Phi(q)}\le-\epsilon|\Phi(z)-\Phi(q)|^2
\]
on the nearby graph. Write $\log^N_q$ for the local inverse exponential map of
$N$ at $q$. On $Q$ near $q$ it agrees with $\log_q$. By \eqref{eq:cubic} the smooth function on $N$
\[
 f(y)=\pair{a}{J_q\log^N_q y}+\tfrac{\epsilon}{3}|\log^N_q y|^2
\]
has positive definite Hessian near $q$ and a strict local maximum
on $S$ at $q$. Indeed, \eqref{eq:cubic} gives $f(z)-f(q)\le -\tfrac{2\epsilon}{3}d(q,z)^2+O(d(q,z)^3)$ on the graph, and $\nabla^2f(q)=\tfrac{2\epsilon}{3}g_N(q)$.
The uniform slope bound keeps the vertical component of every
outward unit normal of the developed epigraph uniformly negative.
Thus we can shrink the chart before taking the maximum so that
the inward vertical at $q$ is carried by $J_q$ to a vector making an
obtuse angle with the normal. Hence $f$ decreases strictly along
inward verticals near $q$. Every nearby point of $Q$ lies on such a
segment starting on the graph, contrary to (ii).

\emph{Rulings.} The length metric of $S$ is complete. A Cauchy
sequence converges in the closed set $S$, hence intrinsically in a
graph chart. Upstairs, short paths between late terms project into
an evenly covered neighborhood of the limit. Thus the tail lies in
one sheet and converges there. The lifted metric on $\widehat S$ is complete.
Local bi-Lipschitz continuity gives equivalence of rectifiability
of a path and its image, so the induced metric equals the lifted
one. Each graph point is interior to a segment of the epigraph.
A supporting plane contains the segment, so it lies on the graph.
By Proposition~\ref{prop:jn}, through each point of $\widehat S$ passes a complete line
with one fixed developed direction.

Choose a common developed unit velocity $e$. The projections $\sigma$
satisfy $\dot\sigma=J_\sigma^{-1} e$ almost everywhere with the frame taken on the lifted
line. The right hand side is continuous and parallel. Thus the
projections are geodesics in the disk, totally geodesic along $Q$.
Write $T_t x$ for the point at time $t$ on the lifted line through
$x\in\widehat S$ with developed velocity $e$. Local injectivity of
$\Phi$ gives uniqueness, by continuation along the line.
For fixed $t$ subdivide the compact segment from $x$ to $T_t x$
so that each subsegment lies in a smaller open set with closure
in a chart of injectivity. A line starting sufficiently near $x$
stays in the first chart for the first subinterval, by taking
the subinterval shorter than the distance to the chart boundary.
There its endpoint depends continuously on the initial point
by the local inverse of $\Phi$. Repeating with finitely many such
subintervals gives continuity of $T_t$. Since
$\Phi(T_t x)=\Phi(x)+te$, translating a rectifiable joining path
preserves its length. Its projection to $X$ bounds the distance
between the two projected geodesics at equal times, independently
of $t$. Thus the geodesics are parallel.
\end{proof}

\section{The convex hull for a fixed line direction}\label{sec:core}

Let $B$ be a piece which does not split. By Proposition~\ref{prop:3wall}, the
only $3$-flats in this piece are its boundary components. Note
that if a $3$-flat $H$ contains a nonflat point $p$, then $\N_p\subset T_pH$.
In fact, $\cR\ge0$ and its restriction to $\Lambda^2T_pH$ vanishes. Hence its image
is contained in $n\wedge T_pH$, where $n$ is a unit normal. Since the image
is nonzero, any vector in the nullity is perpendicular to $n$.

It follows that a geodesic through $\inter B$ which stays nonflat
and tangent to $\N$ cannot meet a boundary component. At a point
of contact it would be tangent to that component, hence contained
in it. In particular the nullity lines through $U_2\cap\inter B$
stay in $\inter B$. Those through nearby points of this open set
are parallel. Indeed, lift a short joining path to the orientation
cover of the nullity line bundle. By Proposition~\ref{prop:nullity}
the parallel unit field there generates a complete isometric flow.
At all times the projected path has the same length.

For a line direction $v$ in $B$, set
\begin{equation}\label{eq:Cv}
 \mathcal C(v)=\hull\left((\VV\cap P_B(v))\ \cup\
     \bigcup_{\substack{F\subset B\text{ a plane}\\ F\text{ carries }v}} F\right).
\end{equation}
Here $P_B(v)$ is the parallel set of a representative line. Each generating
plane is foliated by parallel copies of this line, so the parallel
set contains the hull by convexity and closedness. If the hull has
interior, so does $P_B(v)$. Curvature is then parallel along the product
lines even on the boundary. Thus the generators in \eqref{eq:Cv} are whole
lines and $\mathcal C(v)$ splits off the direction $v$.

Suppose $\mathcal C(v)$ has interior. We seek a boundary component of its transverse
factor with zero ambient curvature on tangent planes. Compare
Schroeder and Strake \cite{SchSt} and Ghomi and Spruck \cite[Theorem~1.1]{GS}. The latter assume
compactness and strictly convex, simply connected boundary components.
Here the boundary is locally Lipschitz, and we shall use the choice
of generators in \eqref{eq:Cv}.

\begin{proposition}\label{prop:second}
If $\mathcal C(v)$ has interior, then it splits off a Euclidean plane containing
the original line direction.
\end{proposition}
\begin{proof}
Write $\mathcal C(v)=\R_v\times Q$, where $v$ denotes the given direction. Then $Q$ has dimension
three. Since $B$ does not split, $\mathcal C(v)\ne B$. If $\mathcal C(v)$ meets a boundary component
of $B$, the product line at the contact point lies in that component.
The whole component therefore lies in $\mathcal C(v)$ by \eqref{eq:Cv} and is a component
of $\partial \mathcal C(v)$. Join an interior point of the hull to an interior point of
the piece outside it, which exists by density. The first exit
gives a component $S_0=\R_v\times S$ of $\partial \mathcal C(v)$ meeting $\inter B$, hence contained in $\inter B$.

\emph{Tangential curvature.} Take $p=(0,q)\in S_0$. If $p\in U_2$,
the product direction is the unique nullity direction at $p$.
The preceding observation puts a neighborhood of $p$ in
$\VV\cap P_B(v)$, contrary to $p\in\partial\mathcal C(v)$.

If $p$ is nonflat, its curvature rank is therefore one. The
product line $\ell(t)=(t,q)$ satisfies the hypotheses of
Proposition~\ref{prop:strips}, since $\Rm$ is parallel along $\ell$.
For small $|s|$, the lines $\Psi(s,\cdot)$ start in $\inter B$,
stay there by the tangency argument above and are parallel to
$\ell$ since $d(\Psi(s,t),\ell(t))\le |s|$. Hence the arc
$s\mapsto\Psi(s,0)$ lies in $\VV\cap P_B(v)\subset\mathcal C(v)$.

Identify $Q$ with the slice through $p$. The flat strip
$\R_v\times[q,y]$ gives
\[
        \log_p(t,y)=t\dot\ell(0)+\log_p(0,y),\qquad y\in Q .
\]
Thus an outward supporting normal $\nu$ of $Q$ at $q$ also supports
$\mathcal C(v)$ at $p$. Applying the supporting inequality to
both signs of $s$ gives $\pair{\nu}{\partial_s\Psi(0,0)}=0$.
This unit nullity vector is perpendicular to $\dot\ell(0)$,
so it belongs to $T_qN=\dot\ell(0)^\perp$. At every differentiability
point $q$ of $S$ it therefore belongs to $T_qS$. The arc itself
need not lie in the boundary. Since the second fundamental form
of the disk $N$ vanishes along $Q$ and $T_qS$ is two-dimensional,
the Gauss equation gives $R^N(a,b)=0$ for $a,b\in T_qS$. This also holds at flat points,
proving (i) of Lemma~\ref{lem:develop}.

\emph{No strictly convex support.} We follow the proof of the
maximum principle of Ghomi \cite[Lemma~2.3 and the remark following it]{GhMP}. There the tensor vanishes on the
boundary. In our case only its normal flux need vanish.
For a related maximum principle for stationary varifolds,
see \cite[Corollary~2.8]{White}.

Restrict the Einstein tensor of $N$ to $Q$,
\[
 T=\Ric_N-\tfrac12\Scal_N\,g_N ,
\]
where $\Scal_N$ is the trace of $\Ric_N$.
The contracted Bianchi identity gives $\operatorname{div}T=0$ in the
interior, and in any orthonormal frame $e_1,e_2,e_3$,
\[
 T(e_1,e_1)=-K_N(e_2,e_3)\ge0.
\]
Here the inequality follows from total geodesy along $Q$.
Thus $T\ge0$, with $T=0$ exactly at the flat points of $Q$.
At a differentiability point of $S$ its tangent plane has zero sectional
curvature by the preceding paragraph. Therefore for the unit normal $\nu$
we have $T(\nu,\nu)=0$, hence $T(\nu,\cdot)=0$.

Suppose $f$ has positive definite Hessian near $q\in S$ and $f|_Q$ has a strict
local maximum at $q$. Choose a small ball $D$ there whose closure misses
the other components, and $c$ with
\[
 \max_{\partial D\cap Q}f<c<f(q).
\]
Let $\beta$ be smooth, nondecreasing, zero on $(-\infty,c]$ and positive above $c$.
On $Q$ extend $\beta(f)T^\sharp\nabla f$ by zero outside the ball, raising one index to form
$T^\sharp$. The field vanishes near $\partial D\cap Q$, has compact support in $Q$ and has
zero flux across $S$ almost everywhere. The divergence theorem in
Lipschitz graph charts gives
\[
 0=\int_{D\cap Q}\left(\beta(f)\pair{T}{\nabla^2f}
        +\beta'(f)T(\nabla f,\nabla f)\right)\,\dd\vol_Q .
\]
Both terms are nonnegative. Diagonalizing the tensor where the
cut-off is positive shows that $T=0$ on the cap $D\cap Q\cap\{f>c\}$, including on $S$ by
continuity. In the interior of $\mathcal C(v)$ only the transverse curvature
can be nonzero. This holds up to the boundary by continuity and
the Gauss equation for the slice. Thus every point of $X$ over the cap is flat.

Each plane carrying $v$ in \eqref{eq:Cv} is a union of $v$-lines and projects
to a complete geodesic in $Q$. If this geodesic entered the cap,
each visit would be a bounded interval by minimality of the
geodesic. Since the cap closure misses the sphere, $f$ would be
strictly convex, greater than $c$ inside and equal to $c$ at both ends.
Thus deleting the cap from $Q$ leaves all projections of the
generators in \eqref{eq:Cv}. The remainder is closed and, by the same argument
on segments, convex. This contradicts the hull property and proves
(ii) of Lemma~\ref{lem:develop}.

\emph{A second direction.} By Lemma~\ref{lem:develop}, $S$ is a union of parallel
lines, so $S_0$ is a union of parallel planes. Hence $C'=\hull(S_0)$ splits off
a plane containing $v$. If $\dim C'=3$, invariance of domain makes $S_0$ open
as well as closed in the smooth three-dimensional disk containing
$C'$. Then $S_0=C'$ is a complete totally geodesic hypersurface without
boundary. Its factor complementary to $\R^2$ is complete, convex,
one-dimensional and without boundary, hence a line. Thus $S_0$ is
a $3$-flat, contrary to Proposition~\ref{prop:3wall}.

Since it contains a topological three-manifold, $C'$ must therefore
have interior. It lies in the original hull, so $S_0$ is still
in its boundary and is a whole component by closedness and
invariance of domain. All other boundary components are
$3$-flats by Lemma~\ref{lem:hull2}(ii), hence lie in $\partial B$.
Thus $\partial C'$ misses $\inter\mathcal C(v)$. It follows that
$C'\cap\inter\mathcal C(v)$ is open and closed in the connected
set $\inter\mathcal C(v)$. It contains $\inter C'\ne\varnothing$.
Taking closures gives $C'=\mathcal C(v)$.
\end{proof}

We next apply the same argument at an interior point. As in
\cite[Corollary~7.2]{ES}, we shall need only the completeness of
the nullity leaves.

\begin{proposition}\label{prop:rankone}
If $B$ does not split, the nonflat points of $\inter B$ have
curvature rank one and are foliated by complete totally geodesic
nullity planes.
\end{proposition}
\begin{proof}
Suppose $p\in U_2\cap\inter B$. For the direction $v$ of its
nullity line, $\mathcal C(v)$ contains a neighborhood of $p$.
Proposition~\ref{prop:second} then gives two independent nullity
vectors at $p$, contrary to Proposition~\ref{prop:nullity}.

Thus on $\VV\cap\inter B$ the nullity has constant dimension two.
Its leaves are flat and totally geodesic by Lemma~\ref{lem:E}.
Along a unit geodesic $\gamma$ in a leaf we can now apply
\eqref{eq:evolution}. Since $\dim\N^\perp=2$, the map
$\Lambda^2P_t$ acts by $\det P_t$ and $\cR_t$ acts by
$\lambda_1(\gamma(t))$ on the same line. Hence
\begin{equation}\label{eq:input}
 \lambda_1(\gamma(t))\det(I-tC_{\dot\gamma(0)})=\lambda_1(\gamma(0))>0
\end{equation}
up to the first zero of the determinant or exit from this open
set. For the differential form of this identity see also
\cite[Lemma~2.1, (2.9), $\kappa=0$]{GG}.
At a finite endpoint the polynomial factor stays bounded, and
so does the curvature. Neither factor can tend to zero. Hence
the geodesic cannot reach a flat point. It cannot meet a boundary
component either. At a nonflat point of a face the limiting
nullity vector is tangent to the face, so total geodesy would
put the entire geodesic in that face. The leaves are therefore complete
and, being flat and totally geodesic in $X$, are embedded planes.
\end{proof}

\section{Separating classes of planes}\label{sec:classes}

Assume $B$ does not split. We call a $2$-flat in $\inter B$ an interior plane.
Every other plane in $B$ lies in a boundary component, or face.
Bounded distance from a face means that the distance to it is
bounded above on the whole plane.

\begin{lemma}\label{lem:share}
Two interior planes sharing a line direction are parallel.
An interior plane sharing a line direction with a face stays within bounded
distance of that face. Different faces share no line direction.
\end{lemma}
\begin{proof}
Let $v$ be the common direction. If two nonparallel interior planes
$F_1,F_2$ carry $v$, we claim that $\mathcal C(v)$ has interior. Their hull splits as
$\R_v\times Y$, where $Y$ contains two nonparallel lines. Only the case of a
three-dimensional hull needs proof. If the interior of $Y$ were flat, exponential
coordinates as in Section~\ref{sec:cut} would identify $Y$ with a
closed convex domain in the Euclidean plane. The convex hull of the two nonparallel
lines would be the whole plane, giving a $3$-flat through an
interior point. Take a relative interior point $p$ of the transverse
slice with $K(T_pY)<0$. It lies in $\inter B$, since a nonconstant segment from $F_1$
to $p$ extends beyond $p$ in the hull. Denote this hull by $D$.

At $p$ the intrinsic nullity of $D$ is exactly the line tangent
to the first factor, since $K(T_pY)<0$. By total geodesy,
$\N_p\cap T_pD$ is contained in this line. On the other hand,
$\dim\N_p=2$ by Proposition~\ref{prop:rankone}, so the intersection
has dimension at least $2+3-4=1$. It is therefore the whole line.
The complete nullity plane through $p$ carries $v$ and has a
direction transverse to $D$. As $\mathcal C(v)$ contains both
sets, its ambient disk at $p$ has tangent space containing
$T_pD+\N_p=T_pX$. Thus $\mathcal C(v)$ has interior
(compare \cite[proof of Lemma~8.1]{ES}).

If one or both flats are faces, $\mathcal C(v)$ contains each face in question,
since planes carrying the common direction fill it. A point of
the other flat off that face gives a four-dimensional hull.
Thus in each case Proposition~\ref{prop:second} gives $\mathcal C(v)=\R^2\times Z$. By Lemma~\ref{lem:parallel} projections
of flats are flats. A point projection to $Z$ puts the flat in a
slice of the first factor. A plane in $Z$ would give a $4$-flat.
A line projection $\ell$ puts the flat in the $3$-flat $\R^2\times\ell$, hence in a
face. Thus interior planes in $\mathcal C(v)$ are parallel to the first factor.
Each face in $\mathcal C(v)$ equals the product of that factor and its projected
line by dimension, so contains a parallel copy of each such plane.
This proves the first two assertions and, by Proposition~\ref{prop:3wall}, the last.
\end{proof}

For each face $H$ put all planes at bounded distance from $H$ in one
class. By convexity and nearest projection these are precisely the
planes parallel to a plane in $H$. Indeed, the distance function
is constant on the plane and projection gives a parallel copy in
the face. Conversely the existence of such a copy gives the required
upper bound. If a plane belonged to two face classes, both faces
would carry every line direction in this plane, contrary to
Lemma~\ref{lem:share}. Elsewhere take the ordinary parallelism classes.
Write $\sim$ for this equivalence relation. Then
\begin{equation}\label{eq:equiv}
 F_1,F_2\text{ share a line direction}\quad\Longrightarrow\quad F_1\sim F_2 .
\end{equation}

As in the proof of \cite[Proposition~5.1]{KW}, points far from both ends of a wide Euclidean slab
give a complete $3$-flat in the limit. In our case the limit must
be a face.

\begin{lemma}\label{lem:width}
There is a uniform bound $W$ on the distances from planes in face classes
to their respective faces, and on widths between planes in any other class.
\end{lemma}
\begin{proof}
Choose $\varepsilon>0$ so small that the $\varepsilon$-neighborhoods of distinct faces
are disjoint. We claim that there exists $L>0$ such that in any
Euclidean slab $\R^2\times[0,l]\subset B$ the part $L\le t\le l-L$ is within distance $\varepsilon$ of $\partial B$.
Otherwise, by taking points far from both ends and outside this
neighborhood, and translating them into a compact set by $\Gamma_B$, we
obtain in the limit a $3$-flat through an interior point. If the
boundary is empty, the same argument bounds $l$ directly.

If $l>2L$, the middle part is connected, hence near a single face $H$.
Every slice is then at distance at most $L+\varepsilon$ from $H$. For a slab joining
a plane to its projection on a face this must be the given face by
uniqueness. Outside the face classes no such long slab can occur.
Thus $W=2L+\varepsilon$ suffices.
\end{proof}

Since planes in a face need not be parallel, we apply Lemma~\ref{lem:disk}
first to a plane and a face, then to two planes.

\begin{lemma}\label{lem:limits}
Suppose $F_i\to F$ and $G_i\to G$ on compact sets.
If $F\sim G$, then $F_i\sim G_i$ for all large $i$.
\end{lemma}
\begin{proof}
First consider planes $F_i$ and faces $H_i$. If disks of radii tending
to infinity in $F_i$ are within a fixed distance $b$ of $H_i$, then
$F_i$ eventually belongs to the class of $H_i$. Otherwise take a
subsequence with unbounded distance on each whole plane. Apply
Lemma~\ref{lem:disk} with $r>\max\{b,W\}$. The limit of the translated
faces is a face by local finiteness. The limit plane contains a line at
constant distance $r$ from this face and parallel to a line in it.
By Lemma~\ref{lem:share} the plane cannot lie in another face and,
if interior, belongs to the class of this face. Its distance to the
face is therefore constant on the whole plane. The value on the
line contradicts Lemma~\ref{lem:width}.

If $F,G$ are in one face class, apply this observation to each sequence
and the fixed face. Convergence on compact sets gives the large disks
by a diagonal choice. Now let $F,G$ be parallel outside the face classes.
If $F_i\not\sim G_i$ on a subsequence, there are growing disks in $F_i$ within
$b=\dist(F,G)+1$ of $G_i$, but the distance is unbounded on $F_i$. Otherwise it would be
constant and nearest projection would map one plane isometrically
onto the other by equality of dimensions. Apply Lemma~\ref{lem:disk} with $r>\max\{b,W\}$.
The translated limits $F',G'$ share a line direction, with a line in $F'$
at constant distance $r$ from $G'$. They are equivalent by \eqref{eq:equiv}. Outside
the face classes they would be parallel at this very distance,
contrary to the width bound. Hence they are in one face class.
Applying the first case to the translated sequences gives a contradiction.
\end{proof}

Let $\mathcal L$ be the closure, for smooth convergence on compact sets, of the
nullity planes through interior nonflat points together with all
planes in faces. It is $\Gamma_B$-invariant. A limit plane may consist of flat points only.

\begin{lemma}\label{lem:separate}
If $\mathcal L$ has inequivalent planes, then
\[
 d_0=\inf\{d(p,q):p\in F,\ q\in G,\ F,G\in\mathcal L,\ F\not\sim G\}
\]
is positive and attained.
\end{lemma}
\begin{proof}
Intersecting members of $\mathcal L$ are equivalent. A nontransverse intersection
gives a common line and we apply \eqref{eq:equiv}. A transverse one would persist
in the original family. But distinct nullity leaves are disjoint,
none meets a face, and planes in a face cannot meet transversally in $X$.

Since $\Gamma_B$ permutes faces and preserves parallelism, it preserves
inequivalence. Translate the first endpoints of a minimizing sequence
into a compact set. The others stay bounded. Taking limits of points
and tangent frames gives planes still inequivalent by Lemma~\ref{lem:limits},
hence disjoint. Thus the minimum is attained and positive.
\end{proof}

\section{A flat strip from a shortest segment}\label{sec:bridge}

We shall use the dimension to choose parallel velocities at the two
endpoints. Write $|\Rm|$ for the tensor norm and $\norm{\Rm}_\infty$ for its supremum
on $X$, finite by compactness of $M$.

\begin{proposition}\label{prop:bridge}
Under the assumption that $B$ does not split, the family $\mathcal L$
has at most one equivalence class.
\end{proposition}
\begin{proof}
Suppose there are distinct classes. Let $d_0>0$ in Lemma~\ref{lem:separate} be realized
at $p\in F$ and $q\in G$ with $F\not\sim G$. The segment $[p,q]$ is normal to both planes.
By parallel translation $T_pF$ and $T_qG$ become two planes in the same
three-space orthogonal to the segment. They have a common line.
Choose unit vectors $a\in T_pF$ and $b\in T_qG$ parallel along the segment and put
\[
 p(t)=\exp_p(ta),\qquad q(t)=\exp_q(tb),\qquad l(t)=d(p(t),q(t)).
\]
Then $l(t)\ge d_0$. Let the segment from $p(t)$ to $q(t)$ be $\gamma_t$. We claim that
\begin{equation}\label{eq:key}
 \int_{\gamma_t}|\Rm|\,\dd\ell\ \le\ 2\norm{\Rm}_\infty\,(l(t)-d_0).
\end{equation}
By convexity $\gamma_t$ lies in the piece. Each nonflat point on it lies
on some $F'\in\mathcal L$, a nullity plane in the interior or a plane in a face.
Use arc length $\rho$ from $p(t)$ on the segment for the moment.
If $\rho<d_0$ and $l(t)-\rho<d_0$ at a nonflat point, the global
minimality of $d_0$ gives $F\sim F'\sim G$, a contradiction. Thus
\[
 \{\rho:\Rm(\gamma_t(\rho))\ne0\}
 \subseteq [0,l(t)-d_0]\cup[d_0,l(t)] .
\]
The union has length at most $2(l(t)-d_0)$, even when the two
intervals overlap. This proves \eqref{eq:key}, where $\dd\ell$
denotes arc length.

Let $\tau_t$ be parallel translation along $\gamma_t$. Set
\[
 D(t)=\tau_t p'(t)-q'(t),\qquad D(0)=0.
\]
Denote by $u_t$ the terminal unit tangent of $\gamma_t$. By the first variation
formula, $l'(t)=-\pair{D(t)}{u_t}$ and hence $|l'(t)|\le |D(t)|$. Parametrize the segments affinely on $[0,1]$
and put $\gamma(s,t)=\gamma_t(s)$. The Jacobi field $J=\partial_t\gamma$ has unit length at both endpoints.
We have $|J|\le1$ along the segment. In fact, by the Jacobi equation,
\[
 \tfrac12\partial_s^2|J|^2=
 |\nabla_sJ|^2-\pair{R(J,\partial_s\gamma)\partial_s\gamma}J\ge0
\]
since $K\le0$. Let $Z(s,t)$ be the parallel translate of $p'(t)$ in the $s$-direction.
Since $\nabla_t Z(0,t)=0$ and $q(t)$ is a geodesic, we obtain
\[
 \nabla_s\nabla_t Z=R(\partial_s\gamma,J)Z,\qquad
 |\nabla_t D|\le\int_{\gamma_t}|\Rm|\,\dd\ell .
\]
Here the norm of the velocity in the segment parameter supplies
the arc length element. Integrate this bound in a parallel frame
along the second endpoint curve, using the zero initial value.
Together with the first variation estimate and \eqref{eq:key}, this
shows that $h(t)=l(t)-d_0+|D(t)|$ satisfies, for $t\ge0$,
\[
 0\le h(t)\le(1+2\norm{\Rm}_\infty)\int_0^t h(u)\,\dd u.
\]
By Gronwall's inequality, applied also with the time reversed,
we obtain $l(t)=d_0$ and $D(t)=0$ for all $t\in\R$. Thus $p(t)$ and $q(t)$ are parallel lines.
By Lemma~\ref{lem:parallel} they bound a complete flat strip. Hence by \eqref{eq:equiv} we have
$F\sim G$, a contradiction.
\end{proof}

\begin{proof}[Proof of Theorem~\ref{thm:pieces}]
If $X$ is flat, it is isometric to Euclidean four-space and no
cutting is necessary. Otherwise cut along the hypersurfaces of
Section~\ref{sec:cut}. Suppose that a lifted piece $B$ does not split.
If $\partial B\ne\varnothing$, it follows from Proposition~\ref{prop:bridge} and the definition of
the face classes that $B$ has just one face. Then $B$ is a closed
half-space. The distance to its boundary is unbounded and
$\Gamma_B$-invariant, contrary to cocompactness.

It remains to consider the case $B=X$. Since $X$ is nonflat, $\mathcal L$ is
nonempty and consists of one parallelism class by Proposition~\ref{prop:bridge}.
For $F\in\mathcal L$, the parallel set $P_X(F)$ is nonempty, closed, convex and
$\Gamma$-invariant. Hence the distance to it is a bounded convex
function on $X$. On each complete geodesic this function is
constant, so it vanishes identically. Thus $P_X(F)=X$, again a
contradiction. This proves the splitting of every lifted piece.

For nonorientable $M$ apply the construction to its orientation
double cover. Periodicity is unchanged on passing to a subgroup
of finite index. Since the uncrossed condition and the end slices
are intrinsic to $X$, the full deck group permutes the cuts.
Thus they descend to disjoint embedded hypersurfaces in $M$,
with the same lifted pieces by the collar argument of
Section~\ref{sec:cut}.
\end{proof}

\section{Collapse along the Euclidean factors}\label{sec:collapse}

By Gromov's inequality \cite[\S0.5, Corollary~(A)]{Gr82} we have
$\norm M\le C_4\operatorname{MinVol}(M)$ for a dimensional constant
$C_4$. Thus it suffices to prove the assertion about minimal volume.
For a nonorientable manifold the same inequality follows by
lifting each metric to the orientation double cover and dividing
both volumes by two. In \cite[\S10]{ES} the Euclidean factors are shrunk before
doubling each piece. We shall match the metrics along
the cuts. For a related construction on higher graph manifolds,
see Connell and Su\'arez-Serrato \cite[proof of Theorem~1]{CS}.

\begin{proof}[Proof of Theorem~\ref{thm:main}]
On the universal cover of a piece $P$ in Theorem~\ref{thm:pieces}
take the span of all parallel fields tangent to the boundary.
Its rank $k$ is positive. Indeed, the product direction is
parallel in the interior, extends smoothly along normal segments
and is tangent to the boundary by completeness of the product
lines. The span is invariant under covering transformations
and descends to a bundle $\mathcal E$ on $P$ with local parallel frames.

\emph{Product collars.} Near a boundary component $H$ write
$g=\dd r^2+h_r$ for $0\le r<b$, where $r$ is the inward normal
distance. Work over a simply connected coordinate patch of $H$.
Each member $u$ of a parallel frame of $\mathcal E$ is tangent
to each level of $r$, since $\pair{u}{\partial_r}$ is constant
along the normal geodesics. For any vector $w$ we have
\[
 \pair{\nabla_u\partial_r}{w}
 =\pair{\nabla_w\partial_r}{u}
 =w\pair{\partial_r}{u}=0 .
\]
Thus $[\partial_r,u]=0$. In collar coordinates $u$ is independent
of $r$, parallel for each $h_r$, and $h'_r(u,\cdot)=0$. These
properties persist if we replace $h_r$ by $h_{\psi(r)}$, where
$\psi:[0,b)\to[0,b)$ is smooth with $\psi(r)=0$ near $0$
and $\psi(r)=r$ near $b$. Indeed, $\partial_r h_{\psi(r)}(u,\cdot)
=\psi'(r)h'_{\psi(r)}(u,\cdot)=0$. The connection formulas in
these collar coordinates therefore give a parallel field $u$ for
the modified metric as well.
Making this change in disjoint collars gives a fixed smooth
metric $\bar g$ which is a product near the boundary and induces
the original flat metric $h_0$ there.

\emph{Shrinking the pieces.} For $L\ge1$ put $t=e^{-L}$ and take
\[
     g_L=t^2\bar g|_{\mathcal E}\oplus\bar g|_{\mathcal E^\perp},
\]
where orthogonality is with respect to $\bar g$. The Levi-Civita
connection of $\bar g$ is also that of $g_L$, since it preserves
both summands and is torsion free. The local parallel frames of
$\mathcal E$ imply that the curvature tensor vanishes whenever
one entry belongs to $\mathcal E$. Thus in computing the sectional curvature of a
$g_L$-orthonormal pair only its projections to $\mathcal E^\perp$
enter, and their $\bar g$-lengths are at most one. The sectional
curvatures are uniformly bounded and the volume of the piece
is $t^k\vol_{\bar g}(P)$.

\emph{Joining the metrics.} On $H$ write $TH=\mathcal E\oplus D$
orthogonally for $h_0$. Both bundles are parallel. Attach to the
piece a collar $[0,L]\times H$ with metric
\[
 \dd s^2+t^2 h_0|_{\mathcal E}+e^{-2a(s)}h_0|_D,\qquad
 a(s)=L\varphi(s/L),
\]
where $\varphi:[0,1]\to[0,1]$ is smooth, zero near $0$ and one
near $1$. Near the first end this agrees with $g_L$. Near the
other end it is $\dd s^2+t^2h_0$, independent of $\mathcal E$.
We can therefore make the original identifications by isometries.
For a one-sided cut, $H$ is the normal double cover and the
metric near the cut is the smooth quotient of a product collar
by the free isometry reversing the normal coordinate and applying
the covering involution on $H$. Lengthening collars does not
change the diffeomorphism type.

Take local Euclidean coordinates on $H$ adapted to the two
parallel bundles, and let $y_i$ denote the coordinates in $D$.
Up to symmetry the only nonzero Christoffel symbols are
\[
 \Gamma^s_{ii}=a'e^{-2a},\qquad \Gamma^i_{si}=-a'.
\]
Thus the curvature operator is diagonal in the coordinate bivectors.
The sectional curvatures of the coordinate planes in $D$ are
$-(a')^2$, those of the planes spanned by $\partial_s,\partial_{y_i}$
are $a''-(a')^2$, and the others vanish. Since $a'=\varphi'(s/L)$
and $a''=L^{-1}\varphi''(s/L)$, these bounds are uniform in $L$.
The volume element is
$t^k e^{-(3-k)a(s)}\dd s\,\dd\vol_{h_0}$, so the collar has volume
at most $Lt^k\vol_{h_0}(H)$.

There are finitely many pieces and $k\ge1$ on each. The resulting
metrics on $M$ have volume $O((1+L)e^{-L})$ and uniformly bounded
absolute sectional curvature. A fixed rescaling gives $|K|\le1$.
Hence $\operatorname{MinVol}(M)=0$ and $\norm M=0$. The construction
also works without cuts, in which case only the rescaling along
$\mathcal E$ is needed.
\end{proof}

\section{An example with no global Euclidean factor}\label{sec:example}

We conclude with the example mentioned after Theorem~\ref{thm:pieces}.
It is a four-dimensional version of the gluing in \cite[p.~1266]{GZ}.
For examples of geometric graph manifolds, see also \cite{FZ}.

Let $\Sigma$ be a hyperbolic pair of pants, i.e., a sphere with three
open disks removed, with geodesic boundary circles of equal
length. It can be obtained by gluing two regular right-angled
hyperbolic hexagons along alternate sides. In a boundary collar
the metric is $\dd t^2+\cosh^2 t\,\dd s^2$, where $s$ is arc length on the boundary.
For small $b>0$, take a smooth nondecreasing function $\zeta:[0,b]\to[0,1]$ equal to zero
near $0$ and one near $b$. Replace $\cosh t$ by
\[
 f(t)=\cosh b-\int_t^b \zeta(r)\sinh r\,\dd r .
\]
Since $0\le\zeta\le1$, we have $f(t)\ge\cosh t\ge1$. Moreover,
\[
 f'(t)=\zeta(t)\sinh t,\qquad
 f''(t)=\zeta'(t)\sinh t+\zeta(t)\cosh t\ge0.
\]
Thus the Gaussian curvature is $-f''/f\le0$. Since $f$ is constant
near $0$ and agrees with $\cosh t$ near $b$, the new metric is smooth and
has a flat product collar. Denote by $a$ the common length of the
three new boundary circles.

Take two copies of $\Sigma\times S^1_a\times S^1_a$, where both circle factors have length $a$.
Use arc length coordinates $(s,x,y)$ on each boundary torus, with $s$
now measured in the new boundary metric. Glue the first pair of
boundary tori by $(s,x,y)\mapsto(x,s,y)$, the second by $(s,x,y)\mapsto(y,x,s)$ and the third as in the first
case. These maps are isometries. The product collars thus give
a smooth nonpositively curved metric on the closed manifold.
Since the two pieces and the gluing tori all have zero Euler
characteristic, $\chi=0$. The argument in Section~\ref{sec:collapse} gives $\norm M=0$.

Suppose there is a parallel field on the universal cover. On
each lifted piece it is a constant linear combination of the
two circle directions, as one sees at a point where the surface
curvature is negative. The first gluing takes the $x$-direction
to a surface direction. Hence the coefficient of the $x$-direction
vanishes. The same piece meets a lift of the second gluing torus,
so the coefficient of the $y$-direction also vanishes. Thus the
universal cover has no nonzero parallel field.

\medskip
\noindent\textbf{Acknowledgments.}
Inkang Kim's research was supported in part by grant RS-2026-25468457
and by KIAS Individual Grant MG031408. Xueyuan Wan's research was
supported by the National Key R\&D Program of China
(Grant No.~2024YFA1013200) and the National Natural Science Foundation
of China (Grant No.~12671100).

\medskip
\noindent\textbf{AI declaration.}
ChatGPT was used in developing and checking parts of the arguments,
in locating references and in preparing the manuscript. The authors verified the
final proofs and take responsibility for the paper.

\end{document}